\documentclass[11pt,a4paper,reqno]{amsart}
\usepackage[T1]{fontenc}
\usepackage{lmodern,amsmath,amssymb,amsthm,mathtools}
\usepackage[a4paper,textwidth=155mm,textheight=238mm,centering,headsep=6mm,headheight=14pt]{geometry}
\usepackage[final,protrusion=true,expansion=true]{microtype}
\usepackage{xcolor}
\definecolor{ink}{RGB}{24,64,87}
\usepackage[unicode,colorlinks=true,linkcolor=ink,citecolor=ink,urlcolor=ink,bookmarksnumbered=true]{hyperref}
\hypersetup{pdftitle={Arcs of size q+1 in odd characteristic},pdfdisplaydoctitle=true,pdfsubject={Finite projective geometry, normal rational curves and Glynn's arc}}
\allowdisplaybreaks[1]
\newtheorem{lem}{Lemma}[section]
\newtheorem{prop}[lem]{Proposition}
\newtheorem{cor}[lem]{Corollary}
\newtheorem*{main}{Theorem}
\usepackage{needspace}
\usepackage{bookmark}
\newcommand{\proofpart}[2]{%
  \par\Needspace{11\baselineskip}\bigskip
  \phantomsection\pdfbookmark[0]{Part #1. #2}{part.#1}%
  {\centering\large\bfseries Part #1. #2\par}\nobreak\medskip
  \noindent\ignorespaces}
\numberwithin{equation}{section}

\newcommand{\F}{\mathbb F}

\newcommand{\cM}{\mathcal M}

\newcommand{\cK}{\mathcal K}
\newcommand{\cQ}{\mathcal Q}
\newcommand{\Om}{\Omega}
\newcommand{\Sym}{\operatorname{Sym}}
\newcommand{\im}{\operatorname{im}}

\newcommand{\row}{\operatorname{row}}
\newcommand{\Span}{\operatorname{span}}
\newcommand{\diag}{\operatorname{diag}}
\newcommand{\topc}{\operatorname{top}}
\newcommand{\dd}{\mathrm d}
\newcommand{\T}{^{\mathsf T}}
\newcommand{\lead}[1]{\par\smallskip\noindent\textit{#1.}\enspace}

\newcommand{\sA}{\mathcal A}
\newcommand{\sD}{\mathcal D}
\newcommand{\pair}[2]{\langle #1,\,#2\rangle}
\title{Arcs of size $q+1$ in odd characteristic}
\author{Dongchun Han}
\address{School of Mathematics, Southwest Jiaotong University, Chengdu 610000, P.R. China}
\email{handongchun@swjtu.edu.cn}
\author{Lian Duan}
\address{Institute of Mathematical Sciences, ShanghaiTech University, Shanghai 201210, P.R. China}
\email{duanlian@shanghaitech.edu.cn}
\hypersetup{pdfauthor={Dongchun Han and Lian Duan}}
\date{}
\begin{document}
\begin{abstract}
Let $q$ be an odd prime power and let $2\le k\le q-1$.
An arc in $\mathrm{PG}(k-1,q)$ is a set of at least $k$ points,
no $k$ of which lie in a common hyperplane.
We prove that every arc of size $q+1$ in this space is a normal
rational curve unless it is projectively equivalent to Glynn's
$10$-arc in $\mathrm{PG}(4,9)$.
\end{abstract}
\maketitle

\section{Introduction}

Let $q$ be a power of a prime $p$. How many vectors can one choose in $\F_q^k$
if every $k$ of them are to form a basis? For $2\le k\le q$ one can
choose $q+1$. Take the columns
\begin{equation}\label{eq:standard}
 v(t)=(1,t,\ldots,t^{k-1})\T\quad(t\in\F_q),
 \qquad v(\infty)=(0,\ldots,0,1)\T.
\end{equation}
Any $k$ finite parameters give a Vandermonde determinant.
If one parameter is $\infty$, expansion along its column gives a
Vandermonde determinant of order $k-1$.

Suppose now that we are given $q+1$ such vectors.
\emph{Could we have chosen them in any other way?}
We are free to change the basis of the space and to multiply each
vector by a nonzero scalar. We call two sets related by these
operations \emph{equivalent}.

Passing from a vector to the line it spans disposes of the scalars.
Our vectors give $q+1$ points in $\mathrm{PG}(k-1,q)$, no $k$ on a
hyperplane. A set of at least $k$ points in this position is called
an \emph{arc} of rank $k$. We use the same term for a family of
representative vectors. The points of \eqref{eq:standard}, in
any projective coordinate system, form a \emph{normal rational
curve}. Here and below we identify a curve with its set of
rational points. An arc contained in such a curve is called
\emph{classical}.

In 1955 Segre \cite[pp.~358--359]{segre-curves} posed three
problems for odd $q$. We follow the formulation of Bruen, Thas
and Blokhuis \cite[p.~442]{bruen-thas-blokhuis}, with $q>k$
in (II) and (III).
\begin{enumerate}
\renewcommand{\labelenumi}{\textup{(\Roman{enumi})}}
\setlength{\itemsep}{1pt}\setlength{\parsep}{0pt}
\item Given $k$ and $q$, what is the maximum size of an arc
      in $\mathrm{PG}(k-1,q)$?
\item For which $k$ and $q$ is every arc of size $q+1$ in
      $\mathrm{PG}(k-1,q)$ a normal rational curve?
\item Given $k$ and $q$, for which $n$ in the range $k\le n\le q$
      does every arc of size $n$ in $\mathrm{PG}(k-1,q)$ lie on a
      normal rational curve?
\end{enumerate}

\noindent
For odd $q$, the MDS conjecture asserts that the maximum in (I) is
$q+1$ for $2\le k\le q$. The first two problems are closely related.
For $3\le k\le q-2$, uniqueness of the Vandermonde construction
in rank $k$ implies the MDS conjecture in rank $k+1$
\cite[Theorem~4]{kaneta-maruta}, \cite[Corollary~26]{ball-lavrauw}.

In the plane, Bose \cite{bose} proved in 1947 that an arc has
at most $q+1$ points when $q$ is odd. Segre's theorem on ovals
\cite{segre-ovals} tells us when equality holds. The points then
form a nonsingular conic, which in the coordinates of
\eqref{eq:standard} has equation $X_0X_2=X_1^2$.
Thus for odd $q\ge5$ any five points of the plane, no three
collinear, determine the remaining $q-4$ points of an arc of
size $q+1$.

In three dimensions Segre proved that for odd $q>4$ every arc
of size $q+1$ is a twisted cubic
\cite[Theorem~III, p.~360]{segre-curves}.
In four dimensions he proved that an arc has at most $q+1$ points
for odd $q>5$ \cite[Theorem~II, p.~360]{segre-curves}.
In particular, Segre had already ruled out an eleven-point arc
in $\mathrm{PG}(4,9)$. Ten is therefore the maximum. In 1986 Glynn
\cite[pp.~44--46, 50]{glynn} showed that it can be attained
in two essentially different ways. By changing just the middle
coordinate in \eqref{eq:standard} he obtained a second
ten-point arc. Up to projective equivalence these are the only
two \cite[Theorem~4.9(ii)]{hirschfeld-thas}.

Hirschfeld and Thas \cite[Section~4.10(i), p.~51]{hirschfeld-thas}
asked whether there are any further exceptions for odd $q$.
Ball and Lavrauw \cite[Conjecture~22]{ball-lavrauw} conjectured
that over \emph{any} finite field every arc of size $q+1$ is a
normal rational curve for $6\le k\le q-5$.
We prove the following result.

\begin{main}
Let $q$ be an odd prime power and let $2\le k\le q-1$.
Every arc of size $q+1$ in $\mathrm{PG}(k-1,q)$ is a normal rational
curve unless it is projectively equivalent to Glynn's
$10$-arc in $\mathrm{PG}(4,9)$.
\end{main}

Five points in general position determine a conic in the plane.
More generally, for $q>k$ there is a unique normal rational curve
through any $k+2$ points in general position in $\mathrm{PG}(k-1,q)$
\cite[Theorem~I, p.~358]{segre-curves}. The curve supplies one
completion to an arc of size $q+1$. The theorem says that, for odd
$q$ and $2\le k\le q-1$ with $(q,k)\ne(9,5)$, this is the only
one. Thus \emph{every arc of size $k+2$ is contained in a unique
arc of size $q+1$} in this range.

Much of the progress on (II) came from (III). For $4\le k\le q-1$,
projecting an arc of size $q+1$ from the span of $k-3$ of its points
gives a planar arc of size $q+4-k$. If every such projection lies
on a conic, the original arc lies on a normal rational curve
\cite[Corollary~25]{ball-lavrauw}. As $k$ increases, fewer points
remain in the plane to force a conic.

For odd $q$, Thas \cite{thas-curves} obtained the classification
for $q>(4k-9)^2$ \cite[Theorem~1]{kaneta-maruta}.
For the subsequent bounds on planar arcs due to Voloch and to
Hirschfeld and Korchm\'aros see \cite[p.~264]{planar-arcs}.
When $q$ is an odd square, Ball and Lavrauw \cite[Corollary~3]{planar-arcs}
obtained the classification for $k\le\sqrt q-\sqrt q/p+1$.
For even $q$ and $k\ge5$, the containment theorem of Bruen, Thas
and Blokhuis \cite[Theorem~5.1 and Corollary~5.2]{bruen-thas-blokhuis}
gave a cubic bound on the required field size in terms of $k$.
Storme and Thas \cite[Theorems~C and~D]{storme-thas} reduced it
to a quadratic bound.

In 2012 Ball \cite[Theorem~1.7]{ball} used Segre's lemma of
tangents to prove the MDS conjecture for $k\le p$, settling the
prime-field case. Ball and De Beule \cite[Theorem~5.2]{ball-debeule}
extended the range to $k\le2p-2$ over proper extensions.
For more recent progress on (I) see Fan \cite{fan}, Chen, Huang
and Zhang \cite{chen-odd}, and the solution of the linear MDS
conjecture by Chen, Huang, Wu and Zhang \cite{CHWZ}.

For problem (II), Ball's result \cite[Theorem~1.8]{ball} gives
uniqueness for $k\le p$ and $2k\ne q+1$, as stated by Chowdhury
\cite[Theorem~1.13]{chowdhury} and by Ball and Lavrauw
\cite[Theorem~36]{ball-lavrauw}. Duality at length $q+1$ interchanges ranks $k$
and $q+1-k$.

For $q=9$ the remaining ranks are accounted for by Segre's theorem
on twisted cubics, Glynn's classification and duality
\cite[Theorems~4.8 and~4.9]{hirschfeld-thas}. Chao and Kaneta
settled $q=27$ \cite{chao-kaneta}, \cite[Table~3.7]{hirschfeld-storme}.
In the first version of this paper we proved the classification
in all ranks for $p\ge5$, and for $\min\{k,q+1-k\}\le q/3$
when $p=3$. The question left open was whether Glynn's construction
had a counterpart over larger fields of characteristic three,
in the middle third of the ranks. The present version rules
this out, including at the middle rank $2k=q+1$, and answers
(II) for all odd $q$.

\subsection*{The proof}
The two ten-point arcs over $\F_9$ will accompany us through the proof.
Write their points as columns $v_i$, and replace each column by
its square $v_i v_i\T$. On the normal rational curve these ten
squares satisfy a linear relation. On Glynn's arc they are independent.

Where can a relation among squares come from? The columns themselves
satisfy many linear relations. Arrange some of these as the rows of
a square matrix, one row for each point. If opposite entries off the
diagonal cancel, the diagonal gives a relation among the squares.
The difficulty is to arrange the cancellation and still have something
left on the diagonal.

In Part~I we construct the rows by taking a coefficient of a polynomial
on a space of linear relations. To vary the diagonal we allow some
of the columns to move. Each moving column gives us one more independent
relation, just enough to determine the curve. This proves the theorem
for $p\ge5$. In characteristic three the argument works up to rank
$q/3$ and, by duality, from rank $q+1-q/3$ onwards.

In Part~II we return to the same coefficient. When $q=3m$ we have
$q-1=2+3(m-1)$, so we can take the coefficient in two stages.
The first leads to a question about products. If we set the cube of
every vector equal to zero, how many distinct columns can we multiply
and still obtain a nonzero product?

For $q\ge27$ in characteristic three and $m<k\le2m$ the answer
is $k+m$. The significance of the last factor is easy to see.
Multiplying a longest nonzero product by any omitted column gives
zero. Differentiating this zero product gives a linear relation
whose coefficients are products of the original length.
We shall use such relations twice, first to recover the parameters
of the curve and then to prove that a longer product is impossible.
For $q=9$ and $k=5$ the two arcs give different answers, eight
and nine. We shall see where this difference enters the proof.

\proofpart{I}{Quadratic relations}
Put $r=\min\{k,q+1-k\}$. Our aim in this part is to prove the
theorem when $p\ge5$ or $3r\le q$. We begin with two ways of
recognizing a normal rational curve. The first will also let us
pass freely between an arc and its dual.

\section{Recognizing a normal rational curve}\label{sec:geometry}

What distinguishes the two ten-point arcs in $\mathrm{PG}(4,9)$?
Write $e_0,\ldots,e_d$ for the coordinate vectors in dimension $d+1$
and put
\[
 \nu_d(u,v)=(u^d,u^{d-1}v,\ldots,v^d)\T,\qquad
 \nu_d(t)=\nu_d(1,t),\qquad
 V_{q,k}=[\,\nu_{k-1}(t):t\in\F_q\mid e_{k-1}\,] .
\]
The columns of $V_{q,k}$ represent \eqref{eq:standard}. Compare
$V_{9,5}$ with Glynn's arc \cite[p.~50]{glynn}, represented by
\begin{equation}\label{eq:glynn}
 G_\eta=\big[\, (1,t,t^2+\eta t^6,t^3,t^4)\T:t\in\F_9\ \big|\ e_4\,\big],
                  \qquad \eta\in\F_9,\quad \eta^4=-1 .
\end{equation}
If $D$ is a determinant of five columns of $V_{9,5}$, the corresponding
determinant of $G_\eta$ is $D-\eta D^3$. Indeed cubing exchanges
$t$ and $t^3$, fixes $t^4$ and replaces $t^2$ by $t^6$.
Since $\eta$ is a nonsquare the new determinant is nonzero.
The four choices of $\eta$ give one projective class. The substitutions
$t\mapsto\lambda t$ and $t\mapsto t^3$ followed by a change of row
basis replace $\eta$ by $\lambda^4\eta$ and $\eta^{-1}$, respectively.
Here $\lambda\in\F_9^\times$. In the second case interchange the
rows of degrees one and three and divide the middle row by $\eta$.
Both changes fix the point at infinity. The four values
$\eta,-\eta,\eta^{-1},-\eta^{-1}$ are distinct since $\eta^4=-1$.

Evaluate the quadratic forms on each family of representatives. On the
ordinary curve the resulting vectors span a space of dimension nine.
Indeed the products of the four unchanged coordinates already give
$1,t,\ldots,t^8$, independent as functions on $\mathbb F_9$.
A quadratic form on the curve is a binary form of degree eight,
so there is no room for a tenth independent evaluation.

On Glynn's arc the same nine products are still independent.
Can a quadric pass through the nine finite points and miss the last
one? Since $t^9=t$, we have
\[
 (t^2+\eta t^6)^2=(1+\eta^2)t^4+2\eta t^8 .
\]
Thus $X_2^2-(1+\eta^2)X_0X_4-2\eta X_4^2$ does just this.
Its value at the last point is $-2\eta$, so the rank is ten.
Equivalently the space of quadrics through the arc has dimension
five, as Glynn showed in \cite[Theorem~4.2]{glynn-quadrics}.
See also Ball \cite{ball-quadrics} for the use of quadrics in
studying arcs.

In other words the ten evaluations on the ordinary curve satisfy
one linear relation, while the ten evaluations on Glynn's arc are
independent. Before looking for such relations we recall how to
recognize the curve.

\subsection{A line in reciprocal coordinates}
We shall sometimes project down to rank one, where we allow
any labelled family of nonzero columns.
We generally take $K=\F_q$ or $\overline{\F}_q$. Extending the
field does not change the ranks of matrices. For a set of labels
$S$, write $S-i$ and $S+i$ for deletion and adjunction of a label.
In an arc of rank $a$ with $N$ points, choose $a$ points
as coordinate vertices. The matrices
\[
                  [\,I_a\mid P\,],\qquad [-P\T\mid I_{N-a}]
\]
are \emph{Gale dual}, meaning that their row spaces are orthogonal
complements. Each square minor of $P$ is nonzero, as one sees by completing
its columns with coordinate vectors. This gives the arc condition for the
dual as well. Projection from a set of points means passing to
the quotient by their span and deleting their labels. On row
spaces, projection requires zero at the chosen positions before
deletion. Duality therefore interchanges projection and deletion.

\begin{lem}[The reciprocal line]\label{lem:line}
Let $2\le a\le N-2$. The arc represented by $[\,I_a\mid P\,]$
is classical if and only if the matrix $(1/P_{ij})$ has rank two.
\end{lem}
\begin{proof}
On a curve through the coordinate vertices the $i$th coordinate
vanishes at the other $a-1$ vertices. It is therefore
$c_i\prod_{b\ne i}l_b$, where $l_b$ is a linear form vanishing at
the parameter of vertex $b$ and $c_i\ne0$. Away from the vertices
taking reciprocals gives the line $[c_i^{-1}l_i]_i$.

Conversely, factor the rank two matrix over the ground field as
\[
                          1/P_{ij}=[p_i,t_j],
\]
where the bracket is a two by two determinant. This just writes
a linear form in two variables as a bracket. The entries and
two by two minors of the reciprocal matrix are nonzero, by those
of $P$. Thus all $[p_i]$ and $[t_j]$ are distinct. The forms
$\prod_{b\ne i}[p_b,t]$ give the coordinate vertices at the $p_i$
and the remaining columns at the $t_j$, up to scaling. Evaluation
at the $p_i$ proves that they form a basis of the binary forms of
degree $a-1$.
\end{proof}

This is the Cauchy matrix criterion of Roth and Seroussi
\cite[Theorems~1 and~2]{roth-seroussi} and Roth and Lempel
\cite[Lemma~7]{roth-lempel}. We shall use three consequences in the range $2\le a\le N-2$.

\begin{enumerate}
\item Any $a+2$ points of an arc determine a unique normal rational
curve. After inversion the last two points determine the line.
Its coordinate functions, in any parametrization of the line,
determine the products of $a-1$ linear forms in the proof above.
\item An arc and its Gale dual are classical together, since the
two reciprocal matrices differ by negative transposition. In fact
the parameters may be taken to be the same. Products of binary forms
of the complementary degrees span the forms of degree $N-2$, whose
evaluations at the $N$ parameters have a unique relation up to scale,
with no zero coefficient.
\item If $a\ge4$ and the projections from two distinct points of
the arc are classical, so is the arc. Include both points in the
basis. Deleting either corresponding row leaves a reciprocal
matrix of rank two. The two matrices share at least two independent
rows, so their row spaces agree. Conversely, projection of a
classical arc just removes the common linear factor from the
forms vanishing at the centre.
\end{enumerate}

\subsection{Quadratic relations}
For an arc
$A=(a_i)_{i\in Y}$ of rank $a$ and size $N$ over a field $K$ of
odd characteristic define
\[
 \sD(A)=\ker\!\left(K^Y\longrightarrow\Sym^2(K^a),\
                 d\longmapsto\sum_{i\in Y}d_i a_i a_i\T\right),
\]
where we identify the symmetric square with symmetric matrices.
Equivalently, $\sD(A)$ is the space of linear relations
among evaluations of quadrics at the $a_i$. For points on the curve,
quadratic evaluation gives all binary forms of degree $2a-2$ up to
scaling at the points. Thus for a classical arc
\[
                    \dim\sD(A)=\max(0,N-2a+1).
\]
At $N=2a+1$ this gives two relations. Conversely,
at this size two relations already determine the curve.
The equality case below is Castelnuovo's lemma
\cite[Theorem~6]{ball-pepe}. Its proof also explains how to find
the reciprocal line.

\begin{lem}\label{lem:relations}
Let $a\ge2$. Every nonzero member of $\sD(A)$ has at least $2a$
nonzero coordinates.
In particular
\[
                   \dim\sD(A)\le\max\{0,N-2a+1\}.
\]
For $N\ge2a+1$, equality implies that $A$ is classical.
When $N=2a$, the coordinatewise reciprocal of a nonzero relation
is a relation for the Gale dual.
\end{lem}
\begin{proof}
Restrict to the $u$ nonzero positions of a relation $d\ne0$.
Write $C$ for the resulting matrix and $D$ for the invertible
diagonal matrix of the nonzero coefficients. Then $CDC\T=0$.
The row spaces of $C$ and $CD$ are orthogonal and both have
dimension $\min(u,a)$. Hence
$2\min(u,a)\le u$. This gives the dimension bound by imposing zeros
at any $N-2a+1$ positions when $N\ge2a$. At $N=2a$, the rows of $CD$ span the whole orthogonal complement,
and $(CD)D^{-1}(CD)\T=0$ gives the reciprocal assertion.

In the equality case restrict to any $2a+1$ labels. Requiring zero
on the others leaves two independent relations. Write this subarc
as $[I_a\mid P]$ and let $z$ span $\ker P$. Every $z_i$ is nonzero.
The two relations remain independent on the last $a+1$ labels, since
a relation supported on the basis vanishes. For each row $j$ choose
a nonzero relation vanishing at the $j$th basis label. If $d$ is
its restriction to the last block, the $j$th row of the matrix
identity says
\[
                          (P_{ji} d_i)_i\in K^\times z .
\]
The reciprocal rows of $P$ therefore lie in a fixed two-dimensional
space, obtained by dividing the restricted relations by $z$
coordinatewise. Keep the basis and vary the last $a+1$ columns.
Every three by three minor of the entire reciprocal block vanishes.
Its rank is two, as required.
\end{proof}

We shall also need to restore a deleted point when $N=2a$.
If one point can be deleted to leave a classical arc and a nonzero
quadratic relation exists on the original arc, the missing point
lies on the same curve. Its coefficient is nonzero, so every
quadric containing the curve contains that point. In standard
coordinates the minors of
\[
               \begin{pmatrix}
                 X_0&X_1&\cdots&X_{a-2}\\
                 X_1&X_2&\cdots&X_{a-1}
               \end{pmatrix}
\]
already cut out the curve, by the geometric progression rule.

\subsection{Ten points over the field of nine elements}\label{sec:nine}
We record here the small cases needed later. The classification
of ten points over $\F_9$ in ranks four and five follows from
Segre and Glynn \cite[Theorems~4.8 and~4.9]{hirschfeld-thas}.
Here is also a direct finite check. It identifies the exceptional
orbit without requiring its group of symmetries.

Let $k=4$ or $5$, put $d=10-k$, and write the matrix as
$[I_k\mid P]$. Row and column scalings make the first row and
first column of $P$ all ones, uniquely. Order the last $d-1$
columns of $P$ by their second entries, in the following order
of the field. Use $\F_3[\iota]$ with $\iota^2=-1$, ordering $a+b\iota$ by
$a+3b$ with $a,b\in\{0,1,2\}$.

Start with the single row of ones. At each step append
$(1,r_2,\ldots,r_d)$ for each ordered choice of $d-1$ distinct
elements of $\F_9\setminus\{0,1\}$, requiring $r_2<\cdots<r_d$
for the second row only. Retain a matrix if every square minor involving
the appended row is nonzero. The counts at each step are as follows.
\[
\begin{array}{c|rrrr|rr}
 &\multicolumn{4}{c|}{\text{number of rows}}&
 \multicolumn{2}{c}{\text{distinct final blocks from}}\\
 k&2&3&4&5& V_{9,k}&G_{1+\iota}\\ \hline
 4&21&42&42&-&42&-\\
 5&35&315&630&630&210&420
\end{array}
\]
Here is the rule for reproducing the last two columns. For each
ordered choice of $k+1$ columns of the indicated matrix, let $B$
consist of the first $k$ and $b$ be the last. For each remaining
column $v$ form
\[
    z(v)=\diag(B^{-1}b)^{-1}B^{-1}v .
\]
Adjoin $z(v)/z(v)_1$ to the column of ones, sorting these new
columns by their second entries, and count each resulting block
only once. These choices exhaust all normalizations, since the
first $k+1$ points form a projective frame. The two sets of
blocks in rank five are disjoint by the quadratic calculation
above. Their counts exhaust the list.

\section{From linear relations to quadratic relations}\label{sec:quadratic}

Suppose that the rows of a square matrix $M$ are relations on the
columns of a matrix $C$, and that opposite entries of $M$ off the
diagonal cancel. If $d$ is the diagonal, then
\begin{equation}\label{eq:basic}
 MC\T=0,\quad M+M\T=2\diag(d)
 \qquad\Longrightarrow\qquad C\diag(d)C\T=0 .
\end{equation}
Indeed, multiply the second equation by $C$ on the left and by
$C\T$ on the right. We are free to divide by two.

We use \eqref{eq:basic} to prove the theorem when $p\ge5$ or
$3r\le q$. By duality take the given arc to have rank $r$.
In rank two the points exhaust the line, which also settles
$q=3$. Suppose $r\ge3$. Write $(v_i)_{i\in X}$ for the given
columns and $(w_i)_{i\in X}$ for their Gale dual in a space $W$
of dimension $\ell=q+1-r$. We work over $\F_q$ in this construction.

The following count explains why we work with the dual arc.

Keep $2r-h$ of the original points, where $0\le h\le r-3$.
The dual of this smaller arc has rank $a=r-h$ on $2a+h$ points.
It has at most $h+1$ independent quadratic relations. If we can
find $h+1$, then for $h>0$ the points we kept lie on a curve.
When $h=0$ we shall first have to recover a second relation.
We do not know in advance which points to keep, or even the
value of $h$.

A single diagonal will suffice if we can vary it in $h$ arguments.
We shall arrange that, on specializing one argument to a column,
the corresponding coordinate of the diagonal vanishes. The support
bound of Lemma~\ref{lem:relations} will then allow us to count the
dimensions one at a time.

\subsection{Putting linear relations in a square}
Adjoin $s=q-3$ arbitrary columns $w_i\in W$ with new labels
$i\in S$, and put $E=X\sqcup S$. We call the labels in $X$ old.
The count $s=(r-3)+(\ell-1)$ lets us put as many as $r-3$ new
labels in our square and still have $\ell-1$ outside it. In
Section~\ref{sec:survive} we shall need the latter to span the
projection of $W$ from one point.

The determinant and inclusion identities used in the length problem
in \cite[Section~12]{ball-lavrauw}, \cite[Sections~4--5]{fan}
and \cite[Sections~3--4]{chen-odd} suggest looking for two sums.
A vector sum will make the rows relations. A scalar sum will
cancel the opposite entries. We state the properties we need of
the coefficients, postponing their construction to
Section~\ref{sec:coefficients}. There will be two indices.
A set $J$ records the columns used to evaluate a multilinear
form. A list $U$ records the factors of a monomial, with
repetitions. In the matrix entry at $(i,y)$ the list will end
in $i,y$. In particular, a repeated last label will distinguish
the diagonal.

\begin{lem}\label{lem:coefficients}
For $J\subset E$ of size $r-1$ and an unordered list $U$ of
$|E|-2r+2$ labels, allowing repetitions, there are scalars $P_J[U]$
with the following properties.
\begin{enumerate}
\item The value is zero if $U$ meets $J$ or repeats a new label.
It is nonzero if $U$ misses $J$ and contains each new label exactly
once. It is linear in each new column absent from $U$ and independent
of each new column occurring once in $U$.
\item For $|J_0|=r-2$ and $|U_0|=|E|-2r+1$,
\begin{equation}\label{eq:sums}
       \sum_{i\in E\setminus J_0} P_{J_0+i}[U]=0,\qquad
       \sum_{i\in E} w_i P_J[U_0 i]=0 .
\end{equation}
\item If a new column $w_b$ equals an old column $w_i$, let
$\sigma$ transpose $b,i$. Then $P_J[U]=P_{\sigma J}[\sigma U]$
whenever $J$ meets $\{b,i\}$ or their combined multiplicity
in $U$ is at most two.
\end{enumerate}
\end{lem}

A single polynomial will give both sums in
Section~\ref{sec:coefficients}. For now, we use the coefficients
to construct the square. For a finite label set $I$ write
\[
 \sA_I=\F_q[z_i:i\in I]/(z_i^2:i\in I),\qquad
 \partial_I=\sum_{i\in I}z_i,\qquad z_B=\prod_{i\in B}z_i .
\]
The reason for using square-zero variables is that multiplication
by $\partial_I$ adds one label in all possible ways, counting
each once. This is precisely the operation in the scalar sum.

Choose $Z\subset E$ of size $2r$ and put $T=E\setminus Z$.
We first make a rectangle, retaining all the columns so that
the vector sum can be used. For $i\in Z$ and $y\in E$ form the entries
\begin{equation}\label{eq:rows}
 R_{iy}=\sum_{\substack{J\subseteq Z-i\\ |J|=r-1}}
      P_J[Tiy]\,z_{Z\setminus(J+i)}
        \qquad\text{in }\sA_Z/(\partial_Z).
\end{equation}
Here $Tiy$ lists $T$ once followed by $i,y$. The vector sum in
\eqref{eq:sums} gives $\sum_y w_y R_{iy}=0$. To see why we have
taken the quotient, fix $i\ne j$ in $Z$ and put $I=Z-\{i,j\}$.
Then $R_{ij}=z_j F$ and $R_{ji}=z_i F$, where
\[
             F=\sum_{\substack{J\subseteq I\\ |J|=r-1}}
                       P_J[Tij]\,z_{I\setminus J}.
\]
In $\partial_I F$ the coefficient at $z_{I\setminus J_0}$ is the
scalar sum in \eqref{eq:sums}, since terms at $T,i,j$ vanish.
Hence $\partial_I F=0$ before passing to the quotient. Thus $R_{ij}+R_{ji}=\partial_Z F=0$
in the quotient. The remaining question is whether this cancellation also forces
every diagonal entry to vanish. Section~\ref{sec:survive} proves
that some diagonal entry survives.

\begin{prop}\label{prop:diagonal}
Suppose $r\ge3$ and either $p\ge5$ or $3r\le q$. For any
old label $y$ there are choices of the new columns and of $Z$
containing $y$ with $|Z\cap S|\le r-3$ such that $R_{yy}\ne0$.
\end{prop}

\subsection{Recovering the curve from a single entry}

We now deduce the assertion of Part~I from
Lemma~\ref{lem:coefficients} and Proposition~\ref{prop:diagonal}.
Among all choices of $Z$, auxiliary columns and diagonal positions
giving a nonzero entry, minimize $h=|Z\cap S|$. Thus $h\le r-3$.
Fix a linear functional on degree $r$ in the quotient
detecting that entry, and apply it to \emph{all} the entries to get
scalars $m_{iy}$. Keep the functional fixed while varying the $h$
new columns in $Z$.

\lead{The dimension of the diagonal space}
Put $Y=Z\cap X$. Project $W$ from the old columns in $T$, writing
$\bar W$ for the quotient and $\bar w_i$ for the images. Then
\[
       a=\dim\bar W=r-h,\qquad |Y|=2a+h.
\]
The matrix $A=(\bar w_i)_{i\in Y}$ represents the Gale dual
of the restriction of the original arc to $Y$.
Every new label in $T$ gives a zero column of $(m_{iy})$ by
repetition. The square $M=(m_{ij})_{i,j\in Z}$ therefore satisfies
$MC\T=0$ for $C=(\bar w_i)_{i\in Z}$. Its new diagonal entries
vanish, and its opposite entries cancel. Hence
$d=(m_{ii})_{i\in Y}\in\sD(A)$.

Suppose a variable column in $Z$ copies an old column in $T$.
Exchanging the two labels and renaming the corresponding variables
takes each old diagonal entry to one in a square with fewer new
labels. By minimality they all vanish. Thus $d$ factors through
$\bar W$ in each variable. If instead a variable copies an old
column $w_i$ \emph{inside} $Z$, the exchange puts a repeated new
label in the list for $m_{ii}$. We have a nonzero multilinear map
\[
  \Phi:\bar W^h\longrightarrow\sD(A),\qquad
                \Phi_i(\ldots,\bar w_i,\ldots)=0 .
\]
For one variable the point is particularly simple. Take a
nonzero value of $\Phi$. The columns in its support span $\bar W$
by Lemma~\ref{lem:relations}, so at least one of them gives a
nonzero value. This second value vanishes at its own label,
where the first was nonzero.

The same argument works one variable at a time. Start with a
nonzero value of the current map. Fix the next variable at a
column in its support so that the remaining map is still nonzero.
Such a column exists by multilinearity. The new values all vanish
at the chosen label, so their span has dropped in dimension.
After $h$ steps we still have a nonzero value. Consequently
\begin{equation}\label{eq:span}
        h+1\le\dim\Span\{d\}\le\dim\sD(A)\le |Y|-2a+1=h+1 ,
\end{equation}
where the span is over all choices, including the single value for
$h=0$. If $h>0$, Lemma~\ref{lem:relations} and duality show that the
original points on $Y$ are classical.

\lead{One point too few}
For $h=0$ we have a relation $d$ of full support on $2r$ points.
Delete $j\in Y$ and denote the dual of the restriction to $Y-j$
by $A_j$. Its size is $2(r-1)+1$ and its rank is $r-1$.
To find the two required relations, replace $j$ in $Z$ by a new
label $b$, transporting the functional by $z_j\mapsto z_b$.
The row argument gives a linear map $\Psi:W\to\sD(A_j)$.
This use of the row identities is valid even for $r=3$. We no
longer need the bound on the number of new labels in the square.
The same two exchanges give
\[
             \Psi(w_j)=d|_{Y-j},\qquad
             \Psi_i(w_i)=0\quad(i\in Y-j).
\]
Some $i\in X-j$ gives $\Psi(w_i)\ne0$ since those columns span $W$.
If $i\in Y-j$, the zero at $i$ proves independence. Otherwise,
exchanging $b,i$ gives a nonzero diagonal $d'$ on the old set
$Y-j+i$ whose restriction to $Y-j$ is $\Psi(w_i)$. It too has full
support. Proportionality on the overlap would make the reciprocals
proportional there. They are quadratic relations on the original
columns by Lemma~\ref{lem:relations}. Extending by zero and subtracting
a multiple would give a relation supported on $\{i,j\}$, impossible.
Thus $A_j$ is classical. By duality the same holds on $Y-j$, and
the reciprocal of $d$ puts back $j$ by the observation following
Lemma~\ref{lem:relations}.

\lead{All the other points}
Fix $y\in X\setminus Y$. Some choice of the variables gives
$m_{iy}\ne0$ for at least one $i\in Z$. Otherwise omit $w_y$ from the projection
centre and discard its column. The same diagonals are relations on
an arc of rank $a+1$ on $Y$, giving the impossible upper bound
$\max(0,h-1)$ in \eqref{eq:span}. Replace $Z$ by $Z'=Z-i+y$.
On identifying $z_i$ with $z_y$, the entry $R_{iy}$ becomes $R'_{yy}$
since $Z'-y=Z-i$ and $(T-y+i)yy=Tiy$. Minimality forces $i$ to
be old. Hence the original arc on $Y-i+y$ is also classical.
It shares $2r-h-1\ge r+2$ points with that on $Y$, so their curves
coincide. This includes every old point.

The argument has left two things to prove. We first show that
the diagonal cannot always disappear in the quotient. We then
construct the coefficients themselves.

\section{A nonzero diagonal}\label{sec:survive}

The rows in \eqref{eq:rows} were constructed modulo the sum of the
variables. The price of this convenient cancellation is that we have
to distinguish a nonzero polynomial from a nonzero residue class.
We start with a square whose diagonal coefficients before reduction
are all nonzero.

Fix $y\in X$ and abbreviate
\[
 L=\ell-1=q-r,\qquad d=|E|-2r=2L-2,\qquad \Om=E-y .
\]
For $T\subset\Om$ of size $d$ with at least $L$ new labels, let
$I=\Om\setminus T$ and $Z=I+y$. Then $|I|=2r-1$ and
$|Z\cap S|\le s-L=r-3$. The entry $R_{yy}$ is represented by
\[
        F_T=\sum_{\substack{B\subset I\\|B|=r}}
                  P_{I\setminus B}[Tyy]z_B\in\sA_I.
\]
Fix $T_0$ containing all of $S$, possible since $d-s=\ell-r\ge0$.
Every coefficient of $F_{T_0}$ is nonzero. We must keep some
coefficient information after imposing $\partial_Z=0$.

\subsection{Eliminating the missing variable}
Suppose every such diagonal entry vanishes for every choice of new
columns. Eliminating $z_y=-\partial_I$ identifies
$\sA_Z/(\partial_Z)$ with $\sA_I/(\partial_I^2)$.
The scalar sum in \eqref{eq:sums} also gives $\partial_I F_T=0$
in $\sA_I$. Thus
\begin{equation}\label{eq:twofactors}
           F_T=\partial_I^2 H_T,\qquad \partial_I^3 H_T=0,
                   \qquad \deg H_T=r-2 .
\end{equation}

Here is the elementary fact about inclusion maps that we need.
For the corresponding homology of subsets see
\cite[Theorem~3.5]{mnukhin-siemons} and \cite[Proposition~2.1]{fan}.
For related bases of the subset algebra see Bier \cite{bier},
Chandler, Sin and Xiang \cite[Theorem~2]{chandler}, and Greene
and Kleitman \cite{greene-kleitman}.

\begin{lem}\label{lem:scalar}
In characteristic $p$, multiplication by $\partial_I$ on the
algebra with $z_i^2=0$ satisfies, in degree $b$,
\[
   \ker\partial_I^t=\im\partial_I^{p-t}
               \quad\text{if }0\le t\le p,\quad 2b+t\le |I|.
\]
Images are taken from the corresponding degree, with negative
degrees zero.
\end{lem}
\begin{proof}
Write $N=|I|$. We have $\partial_I^p=0$. We claim that
multiplication by $\partial_I$ splits into homogeneous chains
of length $p$ and shorter chains whose degrees are centred at
$N/2$. Start with the chain $1$ in zero variables. Adjoin a
square-zero variable $z$ and write an old chain, up to a shift
in degree, as $1,t,\ldots,t^{l-1}$, with $t^l=0$.
The new operator is multiplication by $t+z$. For $l<p$ the vectors
\[
                             1,\qquad t-(l-1)z
\]
start chains of lengths $l+1,l-1$, with the second omitted for
$l=1$. In their common degrees the determinant of the two vectors
in the monomial basis is $\pm l$, by the binomial formula.
Both centres have moved up by half a degree. For $l=p$, the
vectors $1,z$ start two chains of length $p$, by triangularity.

A full chain contributes nothing to the quotient of the kernel
by the image. On a shorter chain of length $l$ starting in degree
$a$, a surviving vector of degree $b=a+j$ would require
$l\le j+t\le p-1$. Since $2a+l-1=N$, this implies
\begin{equation}\label{eq:window}
                         N<2b+t<N+p .
\end{equation}
This proves the assertion, and gives the vanishing above the
middle range as well.
\end{proof}

Applied to $F_T$ the lemma would ask for two more labels. Applied
to $H_T$ it asks for exactly $2(r-2)+3=|I|$. By
\eqref{eq:twofactors} we obtain
\begin{equation}\label{eq:pminus}
                      F_T=\partial_I^{p-1}G_T .
\end{equation}
If $r<p-1$ the right side is zero by degree. This contradicts
$F_{T_0}\ne0$ and already finishes the argument for $q=p\ge5$,
since then $r\le(p+1)/2<p-1$. Assume from now on that $r\ge p-1$.
The only way a further factor of $\partial_I$ can appear is for
$F_T$ to vanish. We find that factor at $T_0$ by varying $T$.

\subsection{Two commuting operations}
Choose the $s$ new columns as copies of distinct old columns other
than $w_y$. Project from $w_y$ and call the images $u_i\in V$, with
$\dim V=L$. The old and the new families separately are arcs.
Remove one label from $T$, leaving $U$ with at least $L$ new
labels. The vector sum in \eqref{eq:sums} on the list $Uyy$ gives
\[
   \sum_{i\in\Om\setminus(J\cup U)}u_i P_J[U i yy]
                  \in\Span\{u_i:i\in U\cap X\}.
\]
The term at $y$ disappears on projection, and the new labels of
$U$ disappear by repetition. The sum is therefore zero in the
quotient by the old columns of $U$. Each time we remove another
label, we shall take an exterior product in just such a quotient.

In row $v$, $0\le v\le L-2$, take disjoint $J,T\subseteq\Om$ with
\[
       |T|=d-v,\qquad |T\cap S|\ge L,\qquad
       B=\Om\setminus(J\cup T),\qquad b=|B|.
\]
An array $g$ of degree $b$ in this row has entries
\begin{equation}\label{eq:marks}
         g(J,T)\in\bigwedge^v V_T,\qquad
         V_T=V/\Span(u_i:i\in T\cap X).
\end{equation}
With $B$ taken at the output, define
\[
 (\partial g)(J,T)=\sum_{i\in B}g(J+i,T),\qquad
 (\delta g)(J,T)=\sum_{i\in B}u_i\wedge g(J,T+i).
\]
In the second sum lift the entry from $V_{T+i}$ to $V_T$
in the corresponding exterior power. For a new label these
spaces agree. For an old one any two lifts differ by a multiple
of $u_i$ in the exterior algebra, which wedging with $u_i$ kills.

Both operations raise $b$ by one. The first keeps $T$ fixed and
multiplies the polynomial with monomials $z_B$ by
$\partial_{\Om\setminus T}$. The second raises $v$ by one.
Removing two labels from $T$ in opposite orders gives opposite
exterior products, while the choices from $J$ and $T$ are independent.
Thus
\[
         \partial^p=0,\qquad \delta^2=0,\qquad
                              \delta\partial=\partial\delta .
\]
In row zero the entries are scalars. Set $f(J,T)=P_J[Tyy]$
for $|J|=r-1$. The vector sum above and \eqref{eq:pminus} say
\begin{equation}\label{eq:startarray}
                     \delta f=0,\qquad f=\partial^{p-1}G_0 .
\end{equation}
At $T_0$ every entry of $f$ is nonzero by
Lemma~\ref{lem:coefficients}(1).

\subsection{Solving the equations forwards}
We need $G_0$ to be divisible by $\partial$ at $T_0$, yet
\eqref{eq:startarray} gives little control over the choice
of $G_0$. We can measure its failure to be killed by $\delta$.
Since $\partial^{p-1}\delta G_0=\delta f=0$, we shall write
$\delta G_0=\partial G_1$. Then $\partial\delta G_1=0$ leads
to $\delta G_1=\partial^{p-1}G_2$, and the two powers alternate.
Compare \cite[Section~3]{fan} and \cite[Section~4]{chen-odd}.

For $v=2t+\epsilon$ with $\epsilon\in\{0,1\}$ put
\[
 b_v=r-p+1-(p-2)t,\qquad
 p_v=\begin{cases}p-1&\epsilon=0,\\1&\epsilon=1.\end{cases}
\]
Starting with \eqref{eq:startarray}, we can choose arrays $G_v$
in row $v$ of degree $b_v$ so that
\begin{equation}\label{eq:forward}
                 \delta G_{v-1}=\partial^{p_v}G_v\quad(v\ge1).
\end{equation}
Indeed the left side is killed by $\partial^{p_{v-1}}$ by
commutation and the previous equation. For fixed $T$ the coefficient
space \eqref{eq:marks} is fixed, so Lemma~\ref{lem:scalar} applies
component by component, since
\[
  2(b_{v-1}+1)+p_{v-1}\le2r-p+3\le2r
                            \le 2r-1+v=|\Om\setminus T|.
\]
The preimage has degree $b_{v-1}+1-p_v=b_v$. If this is negative
the left side already vanishes.

We will use the same elementary observation twice. Suppose two
operators on graded spaces satisfy $D^d=A^2=0$ and $AD=\pm DA$. Think of an equation $AH=D^a H'$,
with $0<a<d$, as a way of passing from $H$ to $H'$. If $A$ is
exact at $H$, in the sense that $\ker A=\im A$ in that degree, then
\begin{equation}\label{eq:back}
     H'\in\im A+\im D^{d-a}
             \quad\Longrightarrow\quad H\in\im A+\im D^a .
\end{equation}
Indeed $H'=AU+D^{d-a}V$ gives $AH=D^a AU=\pm AD^a U$.
Thus a nonzero class cannot disappear as the equations proceed,
provided the exponents alternate between $a$ and $d-a$.

Here $D=\partial$ and $A=\delta$. We solve the equations on all
positions, but to read them backwards we may discard some of the
positions. This freedom is important. The old columns that remain
available outside $J$ must be independent.

Retain only positions with
\[
                              |J\cap X|\ge r .
\]
Both operations commute with restriction, because their inputs
keep $J$ or enlarge it. The original $f$ has $|J|=r-1$, whereas
$G_0$ at $T_0$ uses only old labels in $J$, with $|J|=r+p-2$.
The restriction has a geometric purpose as well. At a retained position
the old columns available outside $J$ are independent, since there
are at most $q-r=L$ of them.

\begin{lem}\label{lem:erase}
On the retained positions at row $v$ and degree $b_v$ we have
$\ker\delta=\im\delta$, with zero incoming space at $v=0$.
\end{lem}
\begin{proof}
For $b_v\ge0$ we first check the two inequalities
\[
                 b_v+v<L,\qquad |T|=2L-2-v>L .
\]
Indeed $b_v+v=r-p+1-(p-4)t+\epsilon$. If $p\ge5$, this is
at most $r-p+2\le L-2$ and at most $L-3$ for $t\ge1$.
For $t=0$ we have $v\le1$ and $L\ge12$, since $q\ge2p-3>p$
implies $q\ge p^2$. If $p=3$ then $t\le r-2$, so
\[
                        b_v+v\le2r-3\le L-3 .
\]
This is the only use of $3r\le q$ for $p=3$. In particular
$v\le L-3$ whenever $b_v\ge0$, so the outgoing map at the
last such row is defined.

Fix $J$ and write $A=\Om\setminus J$. If there is an admissible
$T$, its new columns span $V$. Complete the old columns of $A$
to an ordered basis of $V$ with labels $D\subseteq A$. Keep
this basis for every $T$ at this $J$.
The quotient $V_T$ simply deletes the basis vectors at $T\cap X$.
Thus a basis at $T$ consists of the exterior monomials indexed by
\[
                I\subseteq D,\qquad |I|=v,\qquad
                         I\cap(T\cap X)=\varnothing .
\]
A new label may belong to both $T$ and $I$.

Group the terms $(T,I)$ by $|T\setminus D|$. In the highest
occupied layer of a cycle only moves within $D$ matter, since
removing any other label lowers the layer. Within it $\delta$
simply moves a label from $T\cap D$ to $I$, with the exterior
sign. Thus the symmetric difference
\[
                         (T\cap D)\mathbin{\triangle} I
\]
is fixed by every nonzero move. It is nonempty since
$|T\cap D|\ge L-b_v>v$.

For each such difference fix one of its labels $a$, choosing
an old one if possible. Whenever $a\in T$ it can be moved.
Indeed every old label of $T$ belongs to $D$ and is excluded
from $I$. Thus if the difference contains no old label, all
of $T$ is new and $|T|>L$. First clear every term with $a\in I$
by moving $a$ back to $T$ and subtracting the boundary of the
result, with the appropriate sign and coefficient. This is allowed
since $a\notin T$ and hence $a\in B$. Within the current layer,
no other move in this boundary puts $a$ in $I$. The remaining
terms in this layer have $a\in T$, and their moves at $a$ have
distinct targets which no other move can reach. Closedness forces all their coefficients
to vanish. Descend through the layers. At row zero $I$ is empty, so
there is nothing to clear in the first step.
\end{proof}

\begin{proof}[Proof of Proposition~\ref{prop:diagonal}]
Use \eqref{eq:forward} on the retained positions. At the last
row with $b_v\ge0$, the next equation says $\delta G_v=0$.
By Lemma~\ref{lem:erase} this puts $G_v$ in $\im\delta$.
Apply \eqref{eq:back} successively with $d=p$ and $a=p_v$
at the step from $G_{v-1}$ to $G_v$. At row zero there is no
incoming $\delta$, and $p_1=1$. Hence $G_0\in\im\partial$
on the retained positions.

At $T_0$ we discarded no coefficient of $G_0$. Since $\partial$
keeps $T$ fixed, the entire polynomial at $T_0$ is therefore
divisible by $\partial_{\Om\setminus T_0}$. But then
$f=\partial^{p-1}G_0$ vanishes at $T_0$, a contradiction.
\end{proof}

\section{One polynomial for both sums}\label{sec:coefficients}

It remains to supply the coefficients of Lemma~\ref{lem:coefficients}.
Recall that the scalar sum moves a label
in $J$, while the vector sum moves a label in $U$. We will record
both by the same monomial and use the columns of $J$ a second time,
as arguments of a multilinear form.

\subsection{The space of relations}
Let $C$ and $\widetilde C$ be the spaces of relations on the old
columns and on all the columns, respectively. Extend each old
relation by zeros at the new labels. Thus $C\subset\widetilde C$,
of dimensions $r$ and $r+s$. Write $t_i$ for the coordinate
forms on $\widetilde C$, and $x_i$ for their restrictions to
$C$. In particular $x_i=0$ at a new label.

The vector sum we seek already holds on $\widetilde C$, in the
form $\sum_i w_i t_i=0$. We need a linear operation on polynomials
which keeps track of a repeated label. We want two occurrences
of $i$ to supply a factor $x_i$. This suggests starting with
$q-2$ copies of each coordinate and imposing $t_i^q=x_i$.

Use the polynomial ring $\F_q[C]$ of formal polynomials on $C$.
Choose coordinates $z_1,\ldots,z_{r+s}$ on $\widetilde C$ and put
\[
 \mathcal R=\F_q[C][z_1,\ldots,z_{r+s}]
                       /(z_j^q-z_j|_C:1\le j\le r+s).
\]
Here $z_j|_C$ belongs to the coefficient ring. By Frobenius
$t^q=t|_C$ for every linear form $t$ on $\widetilde C$ defined
over $\F_q$. This explains why the construction does not depend
on the coordinates.

Every element has a unique expansion in monomials with exponents
less than $q$. Let $\tau_q$ take the coefficient of $\prod z_j^{q-1}$.
It too is independent of coordinates. Reduction lowers the degree
in the $z_j$, so only the top monomial can contribute after a
linear change. Its coefficient is multiplied by the determinant
to the power $q-1$, as one checks on shears, permutations and
diagonal matrices. This factor is one over $\F_q$.

Write $t_J=\prod_{i\in J}t_i$ for a set of labels, and
$t^U$ for the corresponding product over a list, counting
multiplicities. For a homogeneous polynomial $M$ in the $z_j$
of degree $\ell+1+s$ put
\begin{equation}\label{eq:trace}
               g(M)=\tau_q\left(\prod_{i\in E}t_i^{q-2} M\right).
\end{equation}
With weight one on $z_j$ and $q$ on the linear forms on $C$,
the weight remaining is
$(q-2)|E|+\ell+1+s-(q-1)(r+s)=q(\ell-1)$.
Thus $g(M)$ is homogeneous of degree $\ell-1$ on $C$.
The input degree is the sum $(r-1)+(|E|-2r+2)$ of the
lengths of the two indices of $P_J[U]$. Multiplying the relation
$\sum_i w_i t_i=0$ by a monomial $M_0$ of degree $\ell+s$
and applying the same operation gives
\begin{equation}\label{eq:polyvector}
                         \sum_{i\in E} w_i g(t_i M_0)=0 .
\end{equation}

\subsection{Evaluation on a line}
For $J\subset X$ of size $r-1$, the relations in $C$ vanishing
on $J$ form a line. Order $I=X\setminus J$ as $i_0,\ldots,i_\ell$.
Choose the vector $c_J$ on it with coordinates zero on $J$ and
\[
           c_J(i_j)=(-1)^j\det(w_{i_0},\ldots,
                             \widehat{w_{i_j}},\ldots,w_{i_\ell}).
\]
We need to turn a polynomial on the space of relations into a
multilinear expression in the columns. The line through $c_J$
tells us where to evaluate it. To see the normalization, take the
product of $\ell-1$ distinct coordinates nonzero at $c_J$.
This uses all but two of its nonzero coordinates. The two that remain are determinants.
For a form $g$ of degree $\ell-1$ on $C$, put
\begin{equation}\label{eq:pair}
           \pair{g}{w_J}=\frac{g(c_J)}{\prod_{i\in I}c_J(i)} .
\end{equation}
The quotient is independent of the order, since the degrees differ
by two. We claim it extends uniquely to a symmetric $(r-1)$-linear form
in arbitrary columns, depending linearly on $g$.

Take $g=x_A=\prod_{i\in A}x_i$ with $\ell-1$ distinct old
labels, and write $\phi_A(w)=\det(w_A,w)$ in a fixed order.
If $A$ misses $J$, then $I=A\sqcup\{i,j\}$ and only two
cofactors remain in the denominator. Their signs are opposite
in the order $(A,i,j)$. Consequently
\[
       \frac{x_A(c_J)}{\prod_{i\in I}c_J(i)}
          =-\frac{\prod_{j\in J}\phi_A(w_j)}
                   {\prod_{j\in X\setminus A}\phi_A(w_j)} .
\]
When $A$ meets $J$ both sides vanish. The denominator is fixed as
$J$ varies, and the numerator is linear in each slot. To see that
these products suffice, fix
$q-1$ old labels $Y$ and use all $A\subseteq Y$ of size $\ell-1$.
Evaluation at $c_{Y\setminus A}$ isolates $x_A$, and their number
$\binom{r+\ell-2}{\ell-1}$ is the dimension required. Uniqueness
holds because a multilinear form is determined on distinct old
columns. Fixing all but one of them leaves enough unused columns
to span $W$, so one may free the slots successively.
The same argument with one old label forbidden gives
\begin{equation}\label{eq:pairzero}
           \pair{x_i g'}{w_i,b_2,\ldots,b_{r-1}}=0
               \quad(i\in X,\ \deg g'=\ell-2).
\end{equation}

\subsection{The coefficients}
We can now take
\[
                     P_J[U]=\pair{g(t_J t^U)}{w_J}.
\]
A label common to $J$ and $U$ supplies a factor $t_i^q=x_i$,
which vanishes for a new label and is killed by \eqref{eq:pairzero}
for an old one. This also kills repetitions if we temporarily allow
them in $J$.

With $M_0=t_J t^{U_0}$, apply \eqref{eq:pair} in its multilinear
extension to \eqref{eq:polyvector} to get the vector sum.
With $M_0=t_{J_0}t^U$, contract the same identity against
$g\otimes w\mapsto\pair{g}{w_{J_0},w}$, writing the polynomial
factor first. This gives the scalar sum, since repeated subscripts
contribute zero.

To see how a new column $w_b$ enters, choose, for each
$b\in S$, a relation lifting the $b$th coordinate vector
on the new labels. Its old entries $d_i$
satisfy $\sum_{i\in X}d_i w_i=-w_b$ and may be chosen linearly
in $w_b$ by using a fixed old basis. This splitting gives coordinates
on $\widetilde C$ consisting of coordinates on $C$ and the new
$t_b$. The old forms are $t_i=u_i+d_i t_b$, with $u_i$ independent
of $t_b$. We have $t_b^q=0$. If $b$ is absent from $J$ and $U$,
just one power of $t_b$ is missing in \eqref{eq:trace}. It must
come from one of the terms $d_i t_b$. If $b$ belongs to $J$
the dependence on $w_b$ comes from the pairing instead. One
occurrence in $U$ leaves no dependence, and two give zero.

\lead{Exchange of equal columns}
When $w_b=w_i$, use the lift with $t_i=u-t_b$ and all other old
coordinates independent of $t_b$. If $i,b$ occur $\alpha,\beta$
times in $t_J t^U$, their contribution to the coefficient of
$t_b^{q-1}$ is
\[
 [t_b^{q-1}]\,t_b^{q-2+\beta}(u-t_b)^{q-2+\alpha}
 =\begin{cases}
   (2-\alpha)u^{q-3+\alpha}&\beta=0,\\
   u^{q-2+\alpha}&\beta=1,\\
   0&\beta\ge2 .
 \end{cases}
\]
For $\alpha+\beta\le2$ this is symmetric in $\alpha,\beta$.
For larger sums it is divisible by $u^q=x_i$. If one of the two
labels belongs to $J$, the slot $w_b=w_i$ kills this factor by
\eqref{eq:pairzero}. This proves the exchange rule.

\lead{The nonzero values}
Suppose $U$ misses $J$ and uses each new label once. Then $J$ is
old. Put $I=X\setminus J$, $c=c_J$, and let $\nu_i$ count the
occurrences of $i\in I$ in $U$. To evaluate $g$ at $c$ use
the coordinates $t_b$ for $b\in S\cup J$ and $z=t_*/c(*)$ for
one $*\in I$. They are independent since the kernel of the
first $r+s-1$ forms is the line of $c$. Each $t_b$ already occurs
to the power $q-1$ and has $q$th power zero at $c$. Hence in the
remaining factors we can set all these coordinates equal to zero.
This leaves $t_i=c(i)z$ on $I$, with $z^q=1$. The exponent of $z$ is
$(\ell+1)(q-2)+\ell-r+2=q\ell-1$, giving $z^{q-1}$.
Dividing as in \eqref{eq:pair} gives
\[
                         P_J[U]=\prod_{i\in I}c(i)^{\nu_i-2}\ne0 .
\]
This proves Lemma~\ref{lem:coefficients}. With the nonvanishing
proved in Section~\ref{sec:survive}, the argument of
Section~\ref{sec:quadratic} now proves the theorem throughout
the range of Part~I.

One feature of \eqref{eq:trace} has played no part in this
argument. When $q$ is a power of three we can first collect
powers of the variables modulo three. We shall see what this
first step alone tells us about the columns.

\proofpart{II}{Products in characteristic three}
It remains to consider characteristic three with both ranks
greater than $q/3$. The projective line takes care of $q=3$.
For $q=9$ the ranks in question are four, five and six, settled
by Section~\ref{sec:nine} and duality. Except when we return
to the two ten-point arcs, we therefore have
\[
 q=3^b=3m\ge27,\qquad n=q+1,\qquad R=n-k,\qquad
 m+1\le k,R\le 2m.
\]
Write $\Om$ for the ordered set of $n$ labels. We may extend
scalars to $K=\overline{\F}_q$. Whenever we use the Frobenius
identities we choose representatives over $\F_q$.

\section{Products modulo cubes}\label{sec:products}
For a vector space $U$ of dimension $d$, form the graded algebra
\[
 B(U)=\Sym U/(u^3:u\in U).
\]
In a basis the ideal is generated by the cubes of the variables.
The coefficient of the product of all their squares defines
a functional $\topc_U$ in degree $2d$. Multiplication followed by
$\topc_U$ pairs complementary degrees perfectly, as each monomial
has a unique complement. Ordinary derivatives descend to $B(U)$.

\subsection{Extracting the coefficient in two stages}
We return to \eqref{eq:trace}. For now let the given arc have
rank $k$ and its dual rank $R$. Put
\[
           k=m+h,\qquad R=m+s,\qquad h+s=m+1 .
\]
The letter $s$ no longer counts auxiliary columns. We need none
here. In fact, including each auxiliary label once in $M$ would
give exactly the same calculation, since its variable already has
exponent $q-1$ and has $q$th power zero.

With the auxiliary variables removed, $g$ acts on forms
of degree $R+1$. The space $C$ of relations on the dual columns
is the row space of the given arc. Thus its coordinate forms $t_i$ on $C$ are the
original columns. Choose coordinates $z_1,\ldots,z_k$ on $C$ over $\F_q$ and
as before write $x_i$ for the same forms in the coefficient ring.
Now $z_j^q=(z_j^3)^m$. Write $Z_j=z_j^3$ and $Y_i=t_i^3$.
Taking the coefficient of $\prod z_j^{q-1}$ amounts to taking
two coefficients in succession, because
\[
                         q-1=2+3(m-1).
\]
First collect the coefficient of $\prod z_j^2$ over the ring in
the $Z_j$, using $z_j^3=Z_j$. Then take the coefficient of
$\prod Z_j^{m-1}$, using $Z_j^m=z_j|_C$. Denote these operations
by $\tau_3$ and $\tau_m$ in the chosen coordinates.

How many doubled labels can occur in a nonzero coefficient?
In \eqref{eq:trace} take $t_I^2 M$ with $|I|=d$ and $M$ of
degree $R+1-2d$. Each doubled label can be removed, since
$t_i^q=x_i$. After taking out the cubes supplied by
$q-2=3(m-1)+1$, the remaining degree is
\[
                  n-d+R+1-2d=2k+3(s-d).
\]
For $d>s$ this is too small to contribute to $\tau_3$.
For $|I|=s$ and any homogeneous polynomial $M$ of degree $h$
in the $z_j$, the input $t_I^2 M$ has degree $2s+h=R+1$, exactly
as required in \eqref{eq:trace}. We have
\begin{equation}\label{eq:split}
 g(t_I^2 M)=
 \left(x_I\,\tau_m\left(\prod_{i\notin I}Y_i^{m-1}\right)\right)
 \topc_{C^*}\left(\prod_{i\notin I}t_i\cdot M\right).
\end{equation}
Indeed the last product has ordinary degree
$n-s+h=2k$. In degree $2k$ any use of $z_j^3=Z_j$ leaves too few
$z$ factors to reach $\prod z_j^2$. Thus $\tau_3$ is simply the
top coefficient modulo cubes.

The factor in parentheses in \eqref{eq:split} is a nonzero
polynomial. Choose $k-1$
labels outside $I$ and evaluate at a nonzero $c\in C$ over $\F_q$ vanishing
there. All other entries of $c$ are nonzero. Take the corresponding
$k-1$ forms $Y_i$ as coordinates and complete them by
$u=Y_*/c(*)^3$ at a remaining label. Such a change multiplies
the top coefficient by a nonzero scalar. The selected coordinates
already have exponent $m-1$ and their $m$th powers are zero.
We may therefore set these coordinates equal to zero in every
remaining factor. This leaves $Y_i=c(i)^3u$ at the other $m+1$
labels outside $I$, with $u^m=1$. Since $(m+1)(m-1)\equiv m-1
\pmod m$, their product, with the indicated exponents, is a
nonzero multiple of $u^{m-1}$. Also $x_I(c)\ne0$.

By the perfect pairing, $M\mapsto g(t_I^2M)$ is therefore
nonzero precisely when $\prod_{i\notin I}t_i$ survives modulo cubes.
Thus the same coefficient that gave the quadratic relations now
presents us with a product of $n-s=k+m$ distinct columns, with
$h$ places left to fill. This count suggests looking for the
longest nonzero products. For such a product we know in advance
what happens if we fill even one place with an omitted column.

\subsection{The longest nonzero products}
For columns $x_i\in U$ of an arc of rank $d$, put
$P_A=\prod_{i\in A}x_i$ in $B(U)$. Every basis gives a nonzero
product. Define the \emph{critical order} $j$ of the arc by
\begin{equation}\label{eq:long}
              \max\{|A|:P_A\ne0\}=d+j .
\end{equation}
This description shows that the critical order is unchanged
by rescaling or reordering the columns, and by field automorphisms.
For duality a second description is useful. Write the arc as
$[I_d\mid P]$ and use the basis columns as variables. Once we have
multiplied these $d$ variables together, each can occur just once
more. On multiplying by $a$ further columns, the coefficient of
the monomial in which a given set of $a$ variables is doubled
is the permanent of the corresponding submatrix of $P$, the
determinant sum with all signs positive.

Every set of at least $d$ columns contains a basis. Hence $j$ is
the largest order of a nonzero permanent of a square submatrix of
$P$, over all choices of the basis. Taking the complementary basis
on the Gale dual replaces $P$ by $-P\T$. It follows that the two
arcs have the same critical order, even when their ranks differ.

The number $m$ suggested by \eqref{eq:split} is a lower bound
for $j$. To prove this we shall examine the part of the algebra
left over after multiplying a longest product by arbitrary vectors.
An omitted column kills the product. A column already present
kills it when inserted twice. The first observation lets us pass
to a quotient space, and the second gives a relation there for
each of the remaining columns.

\subsection{Products of differences}
If $u^2=v^2=0$, then $(u+v)(u-v)=0$. We shall see that at
one particular degree this simple identity accounts for all
the elements we need.

Let $y_1,\ldots,y_L$ be an arc of rank $D$ over a field $K$ of
characteristic three and put
\[
                  A=\Sym(K^D)/(y_1^2,\ldots,y_L^2).
\]
Since the $y_i$ contain a basis, every element $x$ of degree one has cube zero. For $e=1,2$ we
ask which elements killed by $x^e$ fail to be multiples of $x^{3-e}$.

\begin{lem}\label{lem:square}
Let $d\ge0$ and suppose $x$ extends the arc. In degree $d$ the quotient
$\ker x^e/\im x^{3-e}$ vanishes if $2d+e>D+2$.
At equality it is spanned by the following products.

Choose $D$ of the $y_i$ and take their unique dependence with $x$,
absorbing the nonzero coefficients into the vectors. Pair the
$D+1$ terms if $e=1$, or the $D$ terms other than $x$ if $e=2$.
Take the product of the differences within the pairs.
\end{lem}
\begin{proof}
Write $X$ for the scaled $x$. The sum in any pair of old terms
kills its difference. Hence in the even case ($e=2$) the product
is killed by $X$ itself. In the odd case the pair containing $X$
contributes $X-b$, say. On the product of the other differences
$X$ acts as $-b$, and $b^2=0$.

For a basis, $L=D$, choose the variables so that $x$ is their sum.
The chain decomposition in Lemma~\ref{lem:scalar} gives the strict
vanishing by \eqref{eq:window}. In characteristic three there is
just one short chain. Indeed each time a variable is added its
length alternates between one and two. Starting with the variables
in pairs, the short chain for $u,v$ is generated by $u-v$.
Adjoining two variables to a chain of length one therefore multiplies
its generator by their difference.
In even rank the surviving vector is the product of the paired
differences. In odd rank the terminal vector has one extra factor
$b$, the unpaired variable, which may be replaced by $X-b$
at the cost of a nonzero scalar. This proves both assertions
for a basis. It also settles rank one, where all nonzero columns
give the same square ideal.

Adjoin one more square $y^2$ to the ideal. Keep $A$ for the old
algebra. We argue by induction on the number of columns. Lift a
class in the new algebra to $c\in A_d$ and write
\[
             x^e c=y^2 f,\qquad y^2 x^{3-e}f=0 .
\]
As $x^{3-e}f$ has degree $d+1$, the strict inequality for $y$
gives $x^{3-e}f\in y A$. In $A/(y)$ we are therefore looking at
the same problem with the two exponents interchanged. The rank
has fallen by one, and so has
$2\deg f+(3-e)=2d+e-1$.

At equality we must lift the paired products of the projection.
Each dependence lifts uniquely by adding a multiple $Y$ of $y$,
nonzero by general position. In the next two identities $Q$ is
the product of all the unchanged differences. For $e=1$ the
projected product is $Q$ and $(X+Y)Q=0$, so
\[
                   X(X-Y)Q=2Y^2 Q .
\]
For $e=2$ the projected product is $(X-b)Q$ and
$(X+Y+b)Q=0$, so
\[
             X^2(Y-b)Q=Y^2 b Q,\qquad
                         (X-b)Q\equiv -2bQ\pmod{y}.
\]
Thus in either case the indicated product maps to the chosen
class of $f$ up to a nonzero scalar. Subtracting suitable
multiples of these products from $c$ removes all the projected
classes of $f$. In either range we now have
$f=x^e g+yh$. Then $x^e(c-y^2g)=0$ in $A$, and induction finishes
the proof.
\end{proof}

\begin{cor}\label{lem:detect}
A nonzero symmetric $d$-linear form $T$ ($d\ge1$) vanishing whenever two
arguments equal the same column satisfies
\[
                 d\le\max\{\lceil D/2\rceil,2D-L\}.
\]
If $D=2d-1$ and $L\ge3d-1$, it is nonzero on some product of
paired differences of a dependence on $2d$ columns.
One of these columns may be prescribed.
\end{cor}
\begin{proof}
The form is a functional on $A_d$, since the repeated
arguments correspond to the multiples of the $y_i^2$.
Starting with a basis, the top nonzero degree is $D$.
If that degree is $a>\lceil D/2\rceil$, then $2a+1>D+2$.
The whole degree is killed by the next column, hence divisible
by its square by Lemma~\ref{lem:square} with $e=1$. Each new square relation therefore lowers
the top degree by at least one until the bound holds.

For the second assertion omit the prescribed column $x$.
The remaining algebra has top degree at most $d$, so its degree
$d$ is killed by $x$. Restoring the relation $x^2=0$ leaves
precisely the critical quotient for $e=1$.
\end{proof}

\begin{prop}\label{p:lower}
Let an arc of rank $k$ over a field of characteristic three
have $k+R=3m+1$ points, with $k,R\ge2$. Its critical order satisfies
$j\ge\min\{k,R,m\}$.
\end{prop}
\begin{proof}
We may assume $j<\min(k,R)$. On the rank $R$ side take a set
$G$ of size $R+j$ with $P_G\ne0$. Pairing with it gives a nonzero
symmetric $(R-j)$-linear form.
Each of the $k-j$ omitted columns kills any slot, by maximality.
The omitted columns cannot span, since the form is nonzero.
Each column in $G$ kills two slots by the cube relation.
Quotienting by the omitted columns leaves an arc of size $L=R+j$
and rank $D=R-k+j$. Since $2D-L=R-j-2(k-j)<R-j$, Corollary~\ref{lem:detect} gives
$2(R-j)\le D+1$, or $3m+1\le3j+1$.
\end{proof}

In particular, when $\min(k,R)\le m$ the critical order is
automatically $\min(k,R)$, since the block $P$ has just $k$ rows and $R$ columns.
For $\min(k,R)>m$, on the other hand, the equality $j=m$
puts a restriction on the arc. These are precisely the ranks
for which we need a new argument.

\subsection{The two ten-point arcs again}\label{sec:ten}
What happens at $q=9$ in rank five? In \eqref{eq:glynn} allow $\eta=0$ as well,
and denote the finite columns by $v_t$. In the algebra on
$e_0,\ldots,e_4$ we claim that
\begin{equation}\label{eq:ten}
              \prod_{t\in\F_9}v_t=\eta\,e_0 e_1^2e_2^2e_3^2e_4^2 .
\end{equation}
Thus the parameter that appeared in the separating quadric
of Section~\ref{sec:geometry} occurs again as a top coefficient.

To see why only one coefficient is needed, pair the product
with a vector $z$, obtaining a linear form $\lambda(z)$.
Translations $t\mapsto t+a$ act on the columns by triangular
changes of basis with diagonal entries one. Indeed the increment
of $t^2+\eta t^6$ is a linear combination of $1,t,t^3$, so we
may put that coordinate after $t^3$. Such changes preserve the
top coefficient. Hence $\lambda(v_t)$ is constant. The five
coordinate functions are independent, so $\lambda$ is a multiple
of the first coordinate.

It remains to compute $\lambda(e_0)$. Since $v_0=e_0$, we may
suppress $e_0$ in the other eight factors. Divide each by $t$
(the product of the divisors is $-1$) and pair $t$ with $-t$.
Writing $s=t^2$, we get the four factors
\[
        (e_1+s e_3)^2-s\big((1+\eta s^2)e_2+s e_4\big)^2,
                        \qquad s^4=1 .
\]
Choose the second square at $s,t$ and the first at the
complementary roots $u,v$. In two variables the top coefficient
of a product of two squares is the square of their determinant,
by expansion. Since $(s-t)^2(u-v)^2=-1$ for each of the three
pairings, the initial minus sign cancels and we find
\[
          \lambda(e_0)=\sum_{\{s,t\}} st(1-\eta st)^2=\eta .
\]
Indeed the six products $st$ are $1,-1,\iota,\iota,-\iota,-\iota$,
where $\iota^2=-1$. This proves \eqref{eq:ten}.

The tenth factor $e_4$ kills the product in either case.
For Glynn's arc the nine factors already give $j=4$.
For the ordinary curve every ninefold product vanishes, since
translations and inversion act transitively on its points.
The proof of Proposition~\ref{p:lower} applies also to $m=3$,
so here $j=3$. Thus the two critical orders are $q/3+1$ and
$q/3$, respectively.

It will be useful to keep track of the dual as well. We have
$G_\eta G_{-\eta}\T=0$. Indeed the terms of degree eight in
the product of the middle coordinates cancel, and the sum of
$t^8$ in the last coordinates is cancelled by the point at
infinity. All other powers that occur sum to zero. Thus
$G_{-\eta}$ represents the Gale dual. We shall meet the product
in \eqref{eq:ten} once more in Section~\ref{sec:terminal}.

For $q\ge27$ and $\min\{k,R\}>m$ we have proved $j\ge m$.
What does equality tell us about the arc? Can the inequality
be strict? We shall first show in Sections~\ref{sec:tests}--\ref{sec:end} that equality
determines the curve. We then use the arithmetic of $\F_q$ in
Sections~\ref{sec:four}--\ref{sec:terminal} to rule out strict
inequality.

\section{From products to a pencil of relations}\label{sec:tests}

Assume $j=m$. By duality take $k\le R$ and write
\[
        k=m+h,\qquad R=m+s,\qquad h+s=m+1 .
\]
Let $w_i\in W$ and $x_i\in V$ be the columns of rank $k$ and
$R$, respectively. A longest product on the larger side leaves
$s$ places in the top degree. This is where we can use the
products of $s$ differences of Lemma~\ref{lem:square}.

We first take $h\ge2$. A relation on $R+1$ points is unique
up to scale. On adding one point we obtain a pencil of relations,
and hence a projective line on which to look for the parameters
of our curve. We must choose the extra point so that the products
give some information on this line. At $h=1$ the argument for
choosing it fails. We shall use the smaller side of the duality
in Section~\ref{sec:end} instead.

\subsection{The last nonzero products}
A longest product on the rank $R$ side has $R+m=n-h$ factors.
It is natural to index it by the omitted set $I$. The remaining
degree in the perfect pairing is $2R-(R+m)=s$, giving the symmetric
$s$-linear form
\[
     T_I(u_1,\ldots,u_s)
       =\topc_V\left(\prod_{i\notin I}x_i\cdot u_1\cdots u_s\right).
\]
Here $|I|=h$. Some $T_I$ is nonzero by \eqref{eq:long}. For $i\in I$ the column
$x_i$ kills any slot, meaning that inserting it there gives zero
for all choices of the other arguments. This follows by maximality.
A column outside $I$ kills two slots because its cube is zero. Thus $T_I$ descends to the quotient by $I$,
of rank $R-h=2s-1$. Differentiating a product just one factor longer
gives a relation before any projection is made. Indeed, for
$|J|=h-1$, differentiate $\prod_{i\notin J}x_i=0$ and pair
the resulting products with $s$ arbitrary vectors. This gives
\begin{equation}\label{eq:grad}
                 \sum_{i\notin J} x_i\otimes T_{J+i}=0 .
\end{equation}

The rank $2s-1$ suggests how to evaluate $T_I$.
In the projection any $2s$ columns have a unique linear
dependence up to scale. Pair off its $2s$ terms and insert their
differences in the $s$ slots. The value will be independent of
the pairing up to sign.

\subsection{An alternating value}
Let $T$ be a symmetric $r$-linear form vanishing whenever two
arguments are the same column of the arc.
For $2r$ or $2r+1$ ordered columns $y_i$, choose $c_i$
such that $\sum c_i y_i$ kills a slot. Consider the value
\[
       T(c_1y_1-c_2y_2,\ \ldots,\ c_{2r-1}y_{2r-1}-c_{2r}y_{2r}).
\]
Why use differences? The relation supplies a sum that vanishes
in a slot. Taking differences within each pair leaves a single
alternating quantity. Even with $2r+1$ labels the value alternates
in \emph{all} the labels, including the one left out.

Indeed, hold all but one of the pairs fixed in the odd test.
Let $A,B,C$ be the three values obtained by putting each of the
remaining weighted columns into the free slot. The columns already
paired contribute zero to their sum, since the sum and difference of
a pair in two slots give zero. Thus $A+B+C=0$. In characteristic
three this says
\[
                         A-B=B-C=C-A .
\]
Interchanging the unused label with any other reverses the sign.
These interchanges generate all permutations. A zero last column
gives the even test.

\subsection{Where the extra point comes from}
We shall apply the same test to all the terms of \eqref{eq:grad}.
Take $R+1$ labels $Y$ and a nonzero relation on them. For
$J\subset Y$ of size $h-1$, there are $2s+1$ labels in $Y-J$.
Use the coefficients of the relation as weights on these labels
and apply the odd test to each $T_{J+i}$. The terms of the
relation on $J$ kill a slot, so the test is legitimate. Denote
the values by $b_i$, putting $b_i=0$ on $J$. We obtain a new
relation
\begin{equation}\label{eq:row}
                         \sum_{i\in\Om} b_ix_i=0 .
\end{equation}

We can arrange that this relation is nonzero. Choose $T_I\ne0$.
By Corollary~\ref{lem:detect} there is a nonzero even test on
$2s$ columns after projection from $I$, since there are
$n-h=3s+2h-2$ columns in the quotient. Take these labels together
with $I$ for $Y$. The relation on $Y$ induces the one in the
test, up to scale. For $i\in I$ take $J=I-i$. Leaving $i$
unpaired gives the original test, so $b_i\ne0$.

Now $J$ is nonempty. Since the unique relation on $Y$ uses
every label of $Y$, the new relation must use some $a\notin Y$.
Choose such an $a$. This is all we ask of the new relation at
present. It may have other nonzero entries outside $Y+a$.
The columns on $Y+a$ have rank $R$, so their own relation
space has dimension two. We next show how to read the projected
points from this pencil.

\subsection{Reading the projected points}
Take any $S$ of size $R+2$, with complement $H$ of size $k-2$.
Write the pencil as $\sum_{i\in S}c_i(t)x_i=0$, where the $c_i$
are binary linear forms. Choose $t_i\ne0$ in $\ker c_i$.
These give distinct points on the projective line, since a
nonzero relation cannot omit two labels. Write $y_i$ for the
image of $x_i$ in
\[
           U=V/\Span(x_j:j\in H),\qquad
           d=\dim U=R-k+2=s-h+2 .
\]
Our aim is to find a $U$-valued binary form of degree $d-1$
taking the direction $y_i$ at $t_i$.

For an ordered $h$-tuple $I$ of distinct labels in $S$ apply the
odd test to $T_I$ on $S-I$ with weights $c_i(t)$. As before, the
terms on $I$ kill a slot. Use the inherited order on $S-I$ and
multiply by the sign of the permutation from $S$ to $(I,S-I)$.
The result $G(I;t)$ is alternating in $I$ and homogeneous
of degree $s$ in $t$. Reordering $S$ changes all the signs by the same factor.

The degree $s$ exceeds $d-1$ by $h-1$. We need that many
linear factors, and we need the value at each remaining node
to point in a prescribed direction. Both will follow from the
same sum. For an ordered $(h-1)$-tuple $J$ of distinct labels
in $S$ put
\[
                 F_J(t)=\tfrac12\sum_{i\in S-J}y_iG(J,i;t).
\]
For every ordered $(h-2)$-tuple $K_0$ we have, in $\Sym U$,
\begin{equation}\label{eq:antisum}
                   \sum_{i\in S-K_0} y_i F_{K_0,i}(t)=0 .
\end{equation}
Indeed the terms with $i,j$ and $j,i$ cancel by alternation.
\begin{lem}\label{lem:values}
For every $a\in S$,
\[
     F_J(t_a)=
        \begin{cases}
           y_a G(J,a;t_a)&a\notin J,\\
           0&a\in J .
        \end{cases}
\]
\end{lem}
\begin{proof}
First suppose $a\notin J$. Use \eqref{eq:row} with $Y=S-a$
and the relation at $t_a$. Order $S$ as $(J,a,Y-J)$, keeping
the order used in the test on $Y-J$. Then $b_a=G(J,a;t_a)$. For $i\in Y-J$ we have instead
$b_i=-G(J,i;t_a)$. Indeed interchange $a$ and $i$ in this
ordering. The test is unchanged, since we can leave $i$ unpaired
in the first list and $a$ in the second, in the same position.
Here $x_i$ kills a slot of $T_{J+i}$ and $c_a(t_a)=0$.
The transposition changes the sign. Projection kills every
term of \eqref{eq:row} outside $S$, leaving
\[
                  y_a G(J,a;t_a)=\sum_{i\in Y-J} y_iG(J,i;t_a).
\]
This explains the factor $1/2$.

Now write $J=(K_0,a)$. In \eqref{eq:antisum} at $t_a$ we
know every term except the one at $a$. By the first part,
\[
 0=y_a F_J(t_a)+y_a\sum_{i\in S-J}y_iG(K_0,i,a;t_a)
   =y_a F_J(t_a)-2y_aF_J(t_a).
\]
Cancel $y_a$ in $\Sym U$.
\end{proof}

The test has degree $s$. We have just found the $h-1$ zeros
needed to bring it down to degree $d-1$. Write
\begin{equation}\label{eq:binary}
       F_J(t)=\left(\prod_{j\in J}c_j(t)\right)D_J(t),
                 \qquad D_J\in U\otimes K[\xi,\eta]_{d-1},
                  \quad t=(\xi,\eta).
\end{equation}
Call $H$ \emph{effective} if some $D_J\ne0$. For the extra point $a$
found above, take $S=Y+a$. Then $G(J,a;t_a)$ is the nonzero
$b_a$ up to sign and scale, so Lemma~\ref{lem:values} gives
an effective centre.

Effectiveness is independent of the representatives. If $w_i$
is multiplied by $\lambda_i$ and $x_i$ by $\lambda_i^{-1}$,
the weight $c_i$ acquires a factor $\lambda_i$ which cancels
in every weighted column. In $y_iG(J,i;t)$ the remaining factor
is $\prod_{l\notin J}\lambda_l^{-1}$, independent of $i$.
A change of basis of the pencil merely changes the variables of
the binary forms.

Choose $D_J\ne0$. At least $2s+2-(d-1)=s+h+1$ of its values
on $S-J$ are nonzero. Each has direction $y_i$, and any $d$
of these directions span $U$. Thus the $d$ coefficient vectors
of $D_J$ form a basis. In particular $D_J$ never vanishes on the
projective line and parametrizes a normal rational curve through
the projected points on $S-J$.

For each $j\in J$ we may replace $j$ by some $i\in S-J$ with
$D_{J-j+i}\ne0$. Otherwise \eqref{eq:antisum} at $J-j$
would have just one nonzero term, $\pm y_j F_J$. The two
parametrizations agree on $2s+1\ge d+1$ common parameters.
Their images there contain a projective frame, so the two
projectivities from the standard curve coincide. This accounts
for every point of $S$.

When $h=s$ the conclusion is that the two arcs projected from
$H$ agree label by label up to a projectivity of the line.
Indeed the $c_i$ represent the projected $w_i$ by Gale duality,
and passing from a binary linear form to its zero is a fixed
projectivity.

\subsection{Restoring a point}
What happens to the same polynomial if we restore one point
of the centre? The dimension goes up by one, while the degree
stays the same.

\begin{lem}\label{lem:many}
If $H$ is effective, then for each $a\in H$ at least two
$b\in S$ make $H-a+b$ effective.
\end{lem}
\begin{proof}
Replace $U$ by $U^+=V/\Span(x_j:j\in H-a)$, of dimension $d+1$.
Define $F_J^+$ by replacing $y_i$ by its new image $y_i^+$
in the sum for $F_J$, keeping $G$ unchanged.

At every $t_b$ for which $H-a+b$ is ineffective, both formulas
of Lemma~\ref{lem:values} still hold in $U^+$. Indeed for
$b\notin J$ the projected relation \eqref{eq:row} on $Y=S-b$
has just one extra term, at $a$. Its coefficient is the test
of $T_{J+a}$ on $Y-J$. Up to sign and scale this is
$G(J,a;t_a)$ for the pencil on $Y+a$, since the relation
omitting $a$ is the same relation on $Y$. It vanishes by the
lemma for that centre. The second formula follows from the first
at the same parameter by \eqref{eq:antisum} in $\Sym U^+$.

Suppose at most one replacement succeeds. Choose $D_J\ne0$,
using the exchange just proved to keep the successful label
out of $J$ if there is one.
Then $F_J^+$ still vanishes on $J$. Divide by the same factors
as in \eqref{eq:binary}. At $2s+1$ or more labels of $S-J$
the quotient has nonzero values in the directions $y_i^+$,
since $D_J$ never vanishes. Any $d+1$ of them are independent.
But a binary form of degree $d-1$ has only $d$ coefficient
vectors.
\end{proof}

For $h<s$, fix an effective $H$. The $x$ columns projected
from $H$ are classical
by \eqref{eq:binary}, so by duality the $w$ columns on $S$ are
classical. For each $a\in H$ take a replacement $b$ as above.
The curve on $S-b+a$ shares $R+1\ge k+2$ points with the
curve on $S$, so the curves coincide. This proves classicality
for $2\le h<s$.

At $h=s$ two neighbouring sets share only $k+1$ points. The
argument falls short by one point, just as the degree $d-1$
in \eqref{eq:binary} drops to one.

\section{The middle rank}\label{sec:mid}

Now $s=h$, $m=2h-1$, $k=R=3h-1$, and $h\ge5$.
The forms $D_J$ in \eqref{eq:binary} are now linear.
Thus the two projections agree on a line, but every set of
distinct points on a line is already classical. What would
happen if we put back one point of the centre?

We would have a plane arc. Projecting it from two of its points
would give two lists of parameters, say $t_i$ and $u_i$, for the
other points. If the lists are related by a projectivity, the
points lie on a conic. Indeed, with the two centres at infinity
write the other points as $[u_i:t_i:1]$. The equation
\[
                   u_i=\frac{A t_i+B}{C t_i+D}
\]
becomes a conic equation on clearing the denominator.
To compare the lists we retain the test values for \emph{all}
$I$ on the same $R+1$ labels, with the same relation among
the corresponding columns. They turn out to be the maximal minors
of a matrix from which we can recover the parameters.

\subsection{The test values are maximal minors}
In characteristic three a polynomial has zero second derivative
precisely when its powers of degree two modulo three are absent.
For $3h$ distinct scalars $t_i$ put
\[
   P(t)=\prod_i(t-t_i),\qquad
   C(f)=\big([t^{3j+2}]f\big)_{0\le j<h},\qquad
   E(t_\bullet)=\left(C\left(\frac{P(t)}{t-t_i}\right)\right)_i .
\]
The $3h$ polynomials $P/(t-t_i)$ form a basis in degrees below $3h$,
so the $h$ rows of $E$ are independent.

Take an effective $H$, choose $b\in S$, and put $D=S-b$.
Use $t_b$ as infinity and normalize the other linear forms by
rescaling representatives of the two arcs inversely. The
identification of the projected lines in Section~\ref{sec:tests}
gives coordinates with
\[
 c_i(t)=t-t_i,\qquad y_i=d_i(t_i,1)\T\quad(i\in D),
       \qquad y_b=d_b(1,0)\T,\qquad d_i\ne0\quad(i\in S).
\]
Here $c_i(t)$ means evaluation at $(t,1)$, and $c_b(t)$ is constant. Order $S$ as
$D$ followed by $b$. Write $K_I=[t^h]G(I;t)$ for ordered $h$-tuples
from $D$. At infinity $c_b$ vanishes and every other weight is one.
Thus $K_I$ is the signed even test on $D-I$ using the all-one
relation on $D$.

\begin{lem}\label{lem:volume}
There is a single $\lambda\ne0$ such that for every $I$,
\[
                   K_I=\lambda\det E(t_\bullet)_I
                                         \prod_{i\in I}d_i^{-1}.
\]
\end{lem}
\begin{proof}
By Lemma~\ref{lem:values}, the linear map $D_J$ carries each
$(t_i,1)\T$ with $i\in D-J$ into its own span. There are more
than two such directions, so $D_J$ is a scalar $\rho_J$ times
the identity. The alternating array $\rho$ restricted to $D$
is nonzero by effectiveness and the exchange after
\eqref{eq:binary}.

For $I=(i_1,\ldots,i_h)$ in $D$ set
$Q_I(t)=G(I;t)\prod_{i\in D-I}(t-t_i)$.
It has degree at most $3h$, with coefficient $K_I$ at $t^{3h}$.

We claim that $Q_I''(t)=0$. Fix $a\in D-I$ and in the odd
test for $G(I;t)$ leave $a$ unpaired. At $t_a$ the remaining
weighted columns have sum zero modulo the omitted columns.
In any one pair the sum of its two terms therefore contributes
zero in that slot. Indeed all the other pair sums vanish against
their own differences. The two terms of the chosen difference
thus contribute equally, each half of $G(I;t_a)$ with its sign.
Differentiating the weights gives
\[
        G'(I;t_a)=\tfrac12 G(I;t_a)
                     \sum_{i\in D-I-a}\frac{1}{t_a-t_i}.
\]
The weight at $b$ is constant and contributes nothing.
Since $1/2=-1$, the product rule gives $Q_I''(t_a)=0$.
But $Q_I''$ is a polynomial in $t^3$ of degree at most $h-1$
in that variable, and we have $2h$ distinct zeros. This proves
the claim.

The polynomial $Q_I$ vanishes at $t_i$ for $i\in D-I$.
At $i=i_j$, Lemma~\ref{lem:values} gives
\[
             Q_I(t_i)=(-1)^{h-j}P'(t_i)\rho_{I-i}/d_i .
\]
Indeed moving $i$ to the last slot supplies the sign, and
$d_i G(I-i,i;t_i)=\rho_{I-i}\prod_{l\in I-i}(t_i-t_l)$.
Interpolation yields
\[
       Q_I=K_I P+\sum_{j=1}^h(-1)^{h-j}
                          \rho_{I-i_j}\frac{P}{d_{i_j}(t-t_{i_j})}.
\]
Apply $C$. We have just proved $C(Q_I)=0$. Regard
$(K_I)$ as an $h$-form $\cK$, and the rows of $E$ divided columnwise
by $d_i$ as one-forms $\eta_l$. Then
\[
                        C(P)_l\cK+\rho\wedge\eta_l=0 .
\]
If $C(P)=0$, the nonzero $(h-1)$-form $\rho$ would be divisible
by $h$ independent exterior factors. Make a row change taking
$C(P)$ to the first coordinate vector. Now $\rho$ is a nonzero
multiple of the wedge of the last $h-1$ rows, and $\cK$ a nonzero
multiple of the wedge of all $h$ rows.
\end{proof}

\subsection{Recovering the parameters}\label{sec:scroll}
Which information about the parameters survives a change of
row basis? We shall recognize their cubes by what happens
when we multiply the rows coordinate by coordinate.

\begin{prop}\label{prop:parameters}
Let $h\ge5$. Suppose $(t_i)$ and $(u_i)$ are two lists, each of
$3h$ distinct scalars in a field of characteristic three. If
$\row E(t_\bullet)=\row E(u_\bullet)$, a projectivity of the line
carries the first list to the second, possibly after a transposition
of two labels with identical columns.
\end{prop}
\begin{proof}
Work over the algebraic closure $K$. Put $N=3h$, write $W$ for
the common row space and let $P(X)=\prod_i(X-t_i)$.

\lead{Interpolation by double poles}
In the basis $P/(X-t_i)$ the matrix of $C$ is $E(t_\bullet)$.
Thus $W$ is the annihilator of $\ker C$ in these coordinates.
By interpolation $X^a$ has coordinates $t_i^a/P'(t_i)$ for
$0\le a<N$. Hence $w\in W$ precisely when
\[
             \sum_i\frac{w_i t_i^a}{P'(t_i)}=0
                 \qquad(0\le a<N,\quad a\not\equiv2\pmod3).
\]
The factor $a+1$ vanishes for exactly the powers omitted from
these tests. We can introduce it by differentiating a simple pole.
Indeed the coefficient of $X^{-a-2}$ in the following sum is
$a+1$ times this moment. Hence
\begin{equation}\label{eq:poles}
 w\in W\quad\Longleftrightarrow\quad
 \mathcal R_t(w):=\sum_i\frac{w_i}{P'(t_i)(X-t_i)^2}
                         =O(X^{-N-2})\quad\text{at infinity}.
\end{equation}
Thus $\mathcal R_t(W)$ consists of all rational functions with
this decay whose only possible principal parts are multiples
of $(X-t_i)^{-2}$. In particular there are no simple terms.

The absence of simple terms has a useful consequence.
This interpolation preserves quadratic relations. If $a,b,c,d\in W$
satisfy $a_i b_i=c_i d_i$ for all $i$, then
\[
            \mathcal R_t(a)\mathcal R_t(b)
                    =\mathcal R_t(c)\mathcal R_t(d).
\]
In the difference the fourth-order poles cancel and there are
no terms of order three. The total pole order is at most $2N$,
while the zero at infinity has order at least $2N+4$.

\lead{Multiplication by a cube}
We want to recognize multiplication by a coordinate using only the
space $W$. Multiplication by $X$ introduces simple terms at the poles.
Multiplication by $X^3$ preserves their prescribed form.
Put $T=X^3$ and $U_t=\{w\in W:t^3w\in W\}$, where
$(t^3w)_i=t_i^3w_i$. For $w\in W$ we have
\[
              \mathcal R_t(t^3w)=T\mathcal R_t(w).
\]
Indeed the principal parts agree since $T-t_i^3=(X-t_i)^3$,
and both sides vanish at infinity. Thus $U_t$ has codimension
at most two in $W$. For $T\mathcal R_t(w)$ to have the decay in \eqref{eq:poles}
we need the next three coefficients of $\mathcal R_t(w)$ to
vanish. Of the indices $a=N,N+1,N+2$, the last has $a+1=0$
in $K$.

Interchange the lists if necessary so that $\dim U_u\ge\dim U_t$.
For $0\ne w\in U_u$ form the quotient
\[
                        f=\frac{\mathcal R_t(u^3w)}{\mathcal R_t(w)}.
\]
It is independent of $w$ by cross multiplication and the quadratic
identity above. It is nonconstant, since otherwise the diagonal
operator $u^3$ would act as a scalar on a space of dimension
at least $h-2$.

Choose $0\ne w\in U_u$ with $u^3w\in U_u$. This costs at most
two further dimensions, and $h\ge5$. Then $H=\mathcal R_t(w)$,
$fH$ and $f^2H$ all belong to $\mathcal R_t(W)$. Each has zero
second derivative in characteristic three. Consequently
\[
      0=(f^2H)''-2f(fH)''+f^2H''=2(f')^2H.
\]
Thus $f'=0$, so $f\in K(T)$, as one sees in the basis
$1,X,X^2$ over $K(T)$. Write $f=A(T)/B(T)$ in lowest terms
and put $e=\max(\deg A,\deg B)$.

Let $\mathcal G=B(T)^{-1}\mathcal R_t(U_u)$. For $G\in\mathcal G$
both $AG$ and
$BG$ belong to $\mathcal R_t(W)$. At any finite point at least
one multiplier is a unit, and its reciprocal has zero derivative
there. Thus $G$ still has only the allowed principal parts.
At infinity it vanishes to order at least $N+2+3e$. Hence
\[
                    G,TG,\ldots,T^eG\in\mathcal R_t(W).
\]
If $e\ge2$, the space $\mathcal R_t(U_t)$ contains
$\mathcal G+T\mathcal G$. This space has dimension strictly
greater than $\dim\mathcal G=\dim U_u$, since a nonzero
finite-dimensional space of rational functions cannot be stable
under multiplication by $T$. This contradicts our choice of
lists. Thus $e=1$.

\lead{The exceptional positions}
Let $I$ be the positions where every $w\in U_u$ vanishes.
Off $I$ comparison of the double poles gives $u_i^3=f(t_i)$.
Taking cube roots of the coefficients gives a projectivity there.

All columns of $E$ on $I$ are equal. Indeed if two were independent,
vanishing at these two positions would define $U_u$ in $W$, since
its codimension is at most two. Multiplication by $u^3$ would
then preserve $U_u$.
A nonzero invariant subspace of a diagonal operator with distinct
entries contains a coordinate vector, contrary to the moment
at $a=0$. Proportional columns are equal since the last row is
all ones. No three can be equal. For three such labels $i,j,k$,
write $D$ for the product of the other $N-3$ linear factors.
Then $(E_i-E_j)/(t_i-t_j)=C((X-t_k)D)$ and its cyclic variants
give $C(D)=C(XD)=0$, forcing the square-free polynomial $D$
to be a cube.

Identify the two parameter lines by the projectivity just found,
choosing a chart in which both lists are finite. To check that $W$ is unchanged, write
$\psi(X)=(aX+b)/(cX+d)$ and $\widetilde P$ for the monic
polynomial with roots $\psi(t_i)$. Taking the product of the
differences $\psi(t_i)-\psi(t_j)$ for $j\ne i$ gives
\[
 \widetilde P'(\psi(t_i))=
 \frac{(ad-bc)^{N-1}P'(t_i)}
 {(ct_i+d)^{N-2}\prod_j(ct_j+d)} .
\]
Thus the moment tests on a
polynomial $g$ replace it, up to a common scalar, by
$(cX+d)^{N-2}g((aX+b)/(cX+d))$. Since $N-2=3(h-1)+1$, these
changes preserve the span of the tested powers, namely the span
of linear polynomials times cubes of polynomials of degree at most
$h-1$.

Now $t_i=u_i$ off $I$. Keep the original subspace $U_u$ of $W$.
For $w$ in this subspace, the function $P_t\mathcal R_t(w)$
vanishes at infinity and has at most simple poles, with residues
$w_i$. Since these vanish on $I$, partial fractions give
\[
       P_t\mathcal R_t(w)=\sum_i\frac{w_i}{X-t_i}
        =\sum_i\frac{w_i}{X-u_i}=P_u\mathcal R_u(w),
\]
where $P_t,P_u$ are the two monic node polynomials in this chart.
At each common node off $I$ we can take $w_i\ne0$. The quotient
$P_t/P_u=\mathcal R_u(w)/\mathcal R_t(w)$ has zero derivative
there, since neither double pole has a simple term.
After cancellation write $P_t/P_u=L/M$, with $\deg L,\deg M\le2$.
Then $L'M-LM'$ has degree at most two and at least $N-2$ zeros.
Thus $L/M$ has zero derivative and degree less than three, so it
is constant. This identifies the
remaining parameters up to the stated transposition. The
projectivity is defined over the original field since it matches
three pairs of rational points.
\end{proof}

\subsection{Two pencils in a plane}\label{sec:plane}
Fix an effective $H$ at the middle rank and put back any $a\in H$.
Write $H_0=H-a$ and $S=\Om-H_0$, so $|S|=3h+2$. The projections
of $w_i,x_i$ from $H_0$ are two plane arcs $p_i,p'_i$ on $S$.
With $Y\in K^3$ the forms $c_i(Y)=p_i\T Y$ describe all relations
among the original $x_i$ on $S$. Let $L_i$ be the line $c_i=0$
in the parameter plane.
Call $b\in S$ effective if $H_0+b$ is effective. Its pencil of
relations is parametrized by $L_b$. In particular $a$ is effective.
Lemma~\ref{lem:many} supplies at least three effective labels.

Take any two effective labels $a,b$. The two labelled projectivities
between the respective pencils of $p$ and $p'$ come from a single
plane projectivity. Indeed send $a,b$ to $e_1,e_2$ in each plane
and put the other points in the chart with last coordinate one.
Each pencil fixes the direction of the other centre, so the two
coordinate changes on the affine chart are independent invertible
affine maps. Combining them gives the projectivity.
Three matched directions determine each pencil projectivity,
so all these changes may be made over $\F_q$.

Using the inverse rescalings justified after \eqref{eq:binary},
we can therefore arrange
\[
     p_a=e_1,\quad p_b=e_2,\quad
     p_i=(u_i,t_i,1)\T\quad(i\in D=S-\{a,b\}),\qquad
     p'_i=d_i p_i\quad(i\in S),\quad d_i\ne0 .
\]
On $L_a$ use $Y=(0,-1,t)\T$ and on $L_b$ use $Y=(-1,0,u)\T$.
The forms on $D$ are $t-t_i$ and $u-u_i$. The unused centre gives
the constant $-1$. The projected columns of the second arc
on $D$ are $d_i(t_i,1)\T$ and $d_i(u_i,1)\T$ in the two pencils,
with the same weights $d_i$.

Order $D$ identically both times and append the unused centre last.
Both parameters at infinity give $Y=e_3$ and hence the same
all-one relation on $D$. For every $I\subset D$ of size $h$ the
two leading coefficients $K_I$ coincide since both are the signed
test of $T_I$ on $D-I$. Lemma~\ref{lem:volume} now
gives
\[
                    \row E(t_\bullet)=\row E(u_\bullet).
\]
Indeed the maximal minors are proportional with the same column
weights. Normalizing one nonsingular minor to the identity recovers
all other columns by single replacements.

By Proposition~\ref{prop:parameters}, $u_i=(A t_i+B)/(C t_i+D_1)$ with
at most two exceptions. Here $C\ne0$, for otherwise three points
would be collinear. Hence
\[
       C X_1X_2+D_1 X_1X_3-A X_2X_3-B X_3^2=0
\]
is a nonsingular conic through the two centres and all but at most
two other points. Nonsingularity follows from $C(AD_1-BC)\ne0$.
Any two resulting conics share at least $3h-2>4$ points and
therefore coincide, by restricting one equation to the other
conic. Call this conic $\cQ$. All effective labels lie on it.

If some point lies off $\cQ$, Proposition~\ref{prop:parameters} says that
for every pair of effective centres the same two labels $i,j$
must be interchanged. Indeed a nontrivial interchange moves
both labels off the conic, since the projectivity is injective.
Thus the two exceptional labels are determined by the conic
alone. Take three such centres $a,b,c$.
On a nonsingular conic projection from any one of its points
is a projectivity in the conic parameter, after cancelling the
factor of the centre. Thus the correspondence for $a,b$ matches
the two pencils by their intersections with $\cQ$, since it
does so on at least three ordinary points. The transposition
says that $p_a p_i$ and $p_b p_j$ have the same second intersection
with $\cQ$, counting tangency twice. The pair $a,c$ gives that
same intersection on $p_c p_j$. But $p_b p_j$ and $p_c p_j$
meet only at $p_j$, which lies off $\cQ$. This is impossible.

It follows that all $p_i$ on $S$ lie on $\cQ$. Their row space is
the relation space of the original $x$ columns on $S$. By duality
those columns are classical. Finally return to the initial $H$
and let the restored label run through $H$. The resulting curves
share the $k+2$ points on $\Om-H$ and hence coincide. They cover
the arc. This settles the middle rank.

\section{The first rank above \texorpdfstring{$q/3$}{q/3}}\label{sec:end}

When $h=1$ the set $J$ in \eqref{eq:row} is empty, so the
new relation need no longer use an extra label. We change sides.
In rank $m+1$ the last nonzero product has degree $2m+1$.
There is just one place left in the top degree, and the omitted
columns already determine a hyperplane. This gives a linear
form up to a scalar. We shall need the scalars themselves.

Let $v_i$ have rank $k=m+1$ and $|\Om|=3m+1$. Since $j=m$,
\begin{equation}\label{eq:top}
         P_A=0\quad(|A|=2m+2), \qquad
         P_A\ne0\quad\text{for some } |A|=2m+1 .
\end{equation}
For each ordered $m$-set $J$ put $L_J(z)=\det(z,v_J)$.
By \eqref{eq:top} there are scalars $\gamma(J)$ such that
\[
             \topc(P_{\Om-J}z)=\gamma(J)L_J(z).
\]
Indeed the left side vanishes on $J$, and for some $J$ the scalar
is nonzero by the perfect pairing.

Fix an ordered $(m-1)$-set $H$ for which the numbers
$\Gamma_t=\gamma(H,t)$ are not all zero. Choose the columns in
$H$, in order, as the last $m-1$ coordinate vectors and normalize
the others to have the form
\[
             v_t=(1,t,(f_l(t))_{l\in H})\T,\quad t\in T,
                            \qquad |T|=2m+2.
\]
Indeed projection from $H$ gives distinct points on a line, and
we can take infinity outside this finite set.
Choose $\kappa\ne0$ such that $L_{H,t}(v)=\kappa(v_2-tv_1)$
for all $t$, numbering the first two coordinates $1,2$.
We compute the weights $\Gamma_t$ in these coordinates. Their
zero pattern is unchanged by rescaling the columns or changing
the basis, since the top degree of the algebra is one-dimensional.

\subsection{A quadratic interpolation basis}
Fix $s$ with $\Gamma_s\ne0$. The other $2m+1$ points lie in the
affine chart given by $d(v)=v_2-sv_1\ne0$. Write
\[
 u_t=\frac{v_t}{t-s}=e+x_t,\qquad
 e=(0,1,0,\ldots,0)\T,\qquad x_t\in W=\ker d .
\]
In the basis $v_s,(v_l)_{l\in H}$ of $W$ the coordinates of $x_t$
are
\[
              X_s(x_t)=\frac1{t-s},\qquad
              X_l(x_t)=\frac{f_l(t)-f_l(s)}{t-s}.
\]
Put $U=\prod_{t\ne s}u_t$ and $U_j=\prod_{t\ne s,j}u_t$.
By the definition of the weights,
\[
   \topc(Uv)=\alpha d(v),\qquad
          \alpha=\frac{\kappa\Gamma_s}{\prod_{t\ne s}(t-s)}\ne0.
\]

The reason for choosing an affine chart is the following identity
in the algebra in which every vector has cube zero,
\[
                       uv(u-v)=(u+v)^2(u-v).
\]
Subtracting the left side from the right gives $u^3-v^3$.
Replace $v$ by $-v$. We get $(u+v)(u-v)^2=-uv(u+v)$,
and $u(u-v)^2=v(u-v)^2$ since $(u-v)^3=0$.
Thus, for $t\ne j$ in the chart,
\[
        2\topc\big(U_j(x_t-x_j)^2\big)
                    =-\topc\big(U(u_t+u_j)\big)=-2\alpha .
\]
Here we applied the identity to $u_t,u_j$ and multiplied by the
product of all the other factors in the chart.
The value is constant because $d(u_t)=d(u_j)=1$.

It follows that the polynomials
\[
             B_j(x)=1+\alpha^{-1}\topc\big(U_j(x-x_j)^2\big)
\]
take the values $B_j(x_t)=\delta_{jt}$. They have no mixed
quadratic terms. Indeed two different basis vectors of $W$
would complete $U_j$ to a product of $2m+2$ distinct columns,
which vanishes by \eqref{eq:top}. There are precisely $2m+1$
monomials $1,X_i,X_i^2$ with $i\in H+s$. Hence the $B_j$ are
the interpolation basis for their span.

Only two coefficients are needed. By the definition of $\Gamma_j$,
\[
  \topc(U_j v_s^2)=
  \frac{\kappa\Gamma_j(s-j)}{\prod_{t\ne s,j}(t-s)} .
\]
Consequently
\[
      [X_s^2] B_j=\frac{\topc(U_j v_s^2)}{\alpha}
                       =-\frac{\Gamma_j}{\Gamma_s}(j-s)^2 .
\]
The coefficient of $X_s$ is $-2/(j-s)$ times this, and $-2=1$
in the field. Therefore every polynomial $F$ in the indicated span
satisfies
\begin{equation}\label{eq:weights}
       \sum_{j\ne s}\Gamma_j(j-s)^a F(x_j)
                     =-\Gamma_s[X_s^a]F \qquad(a=1,2).
\end{equation}

\subsection{Recovering the curve}
Fix $l\in H$ and abbreviate $f_t=f_l(t)$. Apply
\eqref{eq:weights} to $1,X_s,X_l,X_l^2$. We obtain
\begin{equation}\label{eq:mom}
       \sum_t\Gamma_t t^a f_t^b=0\quad(a,b\ge0,\ a+b\le2),
       \qquad
       \sum_{t\ne s}\Gamma_t\frac{(f_t-f_s)^2}{s-t}=0
                     \quad(\Gamma_s\ne0).
\end{equation}
Indeed the first identities in the translated coordinates
$t-s,f_t-f_s$ are just the sums of $1,t-s,(t-s)^2,f_t-f_s$,
$(t-s)(f_t-f_s)$ and $(f_t-f_s)^2$ with the given weights.
In particular $\sum_t\Gamma_t v_t=0$, so at least $k+1$ weights
are nonzero.

Here we can use the same principle as in Section~\ref{sec:scroll}.
To lift a quadratic relation from the nodes to rational functions
we count the poles that remain after the leading terms cancel.
This time we start with simple poles. We need just one relation,
the equation of a conic.

Put $P(X)=\prod_{t\in T}(X-t)$ and write
\[
       R_b(X)=\frac{A_b(X)}{P(X)}
             =\sum_{t\in T}\frac{\Gamma_t f_t^b}{X-t}
                           \qquad(b=0,1,2).
\]
The first part of \eqref{eq:mom} gives $R_b=O(X^{b-4})$ at
infinity, hence $\deg A_b\le2m-2+b$.
In $R_0R_2-R_1^2$ the double poles cancel. The coefficient
of $(X-s)^{-1}$ is
\[
          \Gamma_s\sum_{t\ne s}\Gamma_t\frac{(f_t-f_s)^2}{s-t},
\]
which vanishes by the second part of \eqref{eq:mom}.
There are no poles left and the function vanishes at infinity.
Thus $A_0 A_2=A_1^2$, with $A_b(t)=P'(t)\Gamma_t f_t^b$.

Since $\Gamma_s\ne0$, we have $A_0\ne0$.
Write $A_0=M C^2$ with $M$ square-free, the same for all
coordinates. Unique factorization gives $A_1=M C F_l$ and
$A_2=M F_l^2$. Hence
\[
        C,\quad XC,\quad (F_l)_{l\in H}
\]
have degrees at most $m-\lceil\deg M/2\rceil$.
At the nonzero weights their values are the given columns scaled
by $C(t)\ne0$. These columns span, so the $m+1$ polynomials
are independent. Thus $M$ is constant and they form a basis in
degree at most $m$. No weight can be zero, since then the basis
would have a common zero. This proves classicality on $\Om-H$.

Starting with one nonzero $\gamma(J)$, the result for $H=J-i$
allows any single exchange in $J$. Any two $m$-sets are joined by
such exchanges, so every weight is nonzero and we can use every $H$.
Neighbouring choices of $H$ leave $2m+1\ge k+2$ common points,
and hence give the same curve.

We have proved that an arc of critical order $m$ in the range
of Part~II is classical. It remains to show that the critical
order cannot exceed $m$.

\section{Frobenius and the upper bound}\label{sec:four}

We now drop the assumption $j=m$ and the ordering of the two
ranks. We retain
\[
       k=m+h,\qquad R=m+s,\qquad h+s=m+1,\qquad
                         1\le h,s\le m.
\]
We work on the side of rank $R$. To allow either rank to play
this role we choose fresh notation for the two sets of Gale dual
columns, $v_i\in\F_q^k$ and $w_i\in\F_q^R$. We want a product of linear
forms representing the $w_i$, taken modulo cubes. It is convenient
to take cube roots of their coefficients first. Since $3m=q$,
this is just the $m$th power map on $\F_q$. Put
\[
 V_i(v)=v_i\T v,\qquad X_i(x)=\sum_{\nu=1}^R w_{\nu i}^{m}x_\nu .
\]
Thus $X_i^3=\sum_\nu w_{\nu i}x_\nu^3$. The orthogonality
$\sum_i w_i v_i\T=0$ and its $m$th power
give two polynomial identities
\begin{equation}\label{eq:frob}
                  \sum_i X_i^3 V_i=0,\qquad \sum_i X_i V_i^m=0 .
\end{equation}
For $E\subseteq\Om$ let $X_E$ be the product of the $X_i$ with
$i\in E$. Write $P_E$ for its image in the quotient
\[
                      B=K[x_1,\ldots,x_R]/(x_1^3,\ldots,x_R^3).
\]
By \eqref{eq:long} and Frobenius invariance, $j\le m$ means that
every product of $R+m+1$ distinct $X_i$ vanishes in $B$. There are
\[
                    c=n-(R+m+1)=2m-R=h-1
\]
columns missing from such a product. With $c=0$ we have just one
product to consider. With $c=1$ we may exchange the two ranks,
since on the other side $c$ becomes $m-2\ge2$.

\subsection{Where could the omitted points lie?}
Suppose $c\ge2$ and $P_{\Om-J}\ne0$ for some $c$-set $J$.
If we keep all but one of the omitted labels fixed, the last
one has considerable freedom.

\begin{lem}\label{lem:exchange}
For each $(c-1)$-subset $I$ of $J$, there are at least $R+1$
choices of $i\notin I$ for which $P_{\Om-(I+i)}\ne0$.
\end{lem}
\begin{proof}
Put $E=\Om-I$. If $P_E\ne0$ every $i\in E$ works.
Otherwise differentiate as in \eqref{eq:grad} to obtain
\[
                0=\dd P_E=\sum_{i\in E}X_i\otimes P_{E-i}.
\]
One coefficient is nonzero by the choice of $J$. At least
$R+1$ must be nonzero, since any $R$ of the $X_i$ are independent.
\end{proof}

Fix $o\in J$. We shall show that all points which can be
omitted together with $o$ lie in a single hyperplane. This
will finish the proof. Indeed, keep $o$ among the $c-1$ fixed
labels in Lemma~\ref{lem:exchange}. The possible last columns
$w_i$ span $K^R$.

Here is the linear map that will give the hyperplane. Remove
$o$ and put
\[
     T=\Om-o,\qquad \tau=V_o(v),\qquad
     I_o=(X_i V_i(v):i\in T)\subset K[x,v].
\]
The ideal records the factors belonging to the remaining labels.
Indeed
\[
              X_o^3\tau=-\sum_{i\ne o}X_i^2(X_iV_i)\in I_o
\]
by the first identity in \eqref{eq:frob}.
Thus multiplication by $\tau$ already kills the cube corresponding
to $o$ in this quotient. For the other points we must allow
more powers of $\tau$. We shall use
\begin{equation}\label{eq:Lo}
 L_o:K^R\longrightarrow K[x,v]/I_o,\qquad
 z\longmapsto\left[\tau^{m-2}\sum_{\nu=1}^R z_\nu x_\nu^3\right].
\end{equation}
In particular $L_o(w_i)=[X_i^3\tau^{m-2}]$. The exponent will
arise in Section~\ref{sec:terminal} when we set aside two labels
in a calculation starting with the second identity in \eqref{eq:frob}.
It is essential to get this exponent right. One more power of
$\tau$ would kill the images of \emph{all} the columns.

For $c\ge2$ it therefore suffices to prove the following two assertions.
\begin{equation}\label{eq:aim}
 \begin{gathered}
       L_o\ne0,\\
       |J|=c,\quad o\in J,\quad P_{\Om-J}\ne0
       \quad\Longrightarrow\quad w_i\in\ker L_o\quad(i\in J).
 \end{gathered}
\end{equation}
The kernel of a nonzero linear map lies in a hyperplane,
and this is all the geometry requires.

\subsection{Divisibility and linear relations}
How does a product in $B$ lead to a statement about the ideal
$I_o$? An expression in this ideal is a sum of multiples of the
$V_i$, with the coefficient at $i$ divisible by $X_i$. Two
expressions for the same element differ by a relation with
these divisibilities. We shall have to keep track of relations
among these relations as well.

We use the Koszul calculations of Chen, Huang, Wu and Zhang
\cite[Sections~4--5]{CHWZ}, in particular their restriction to a
hyperplane and change of variables. At length $q+1$ we reach a
degree in which exactness fails. The forms that survive in this
degree will be essential.

\lead{The forced factors}
Let $T$ be a set of $N$ labels and let $X_i$, $i\in T$, be
linear forms in $R\ge1$ variables $x$. We assume general
position, meaning that every subfamily of at most $R$ is
independent.
Write $X_I=\prod_{i\in I}X_i$. Consider arrays $(f_I)$
indexed by subsets of $T$, with entries in a vector space. The support of an array is
the union of the $I$ for which $f_I\ne0$.

The entries may, for instance, be polynomials in other variables.
Suppose $X_I$ divides $f_I$. Setting $X_i=0$ then deletes
label $i$. If every nonzero array satisfying our equations
needs all $N$ labels, each $X_i$ must divide the entire array.
Here is the same observation when some labels can be deleted.

\begin{lem}\label{lem:support}
Let $L$ be a $K$-vector space of arrays independent of $x$,
and $L(E)$ the subspace of arrays supported on $E\subseteq T$.
Suppose every nonzero member of $L$ needs at least $d$ labels,
where $d\ge N-R+2$.
Then
\[
 \{f\in K[x]\otimes L:X_I\mid f_I\text{ for all }I\}
        =\sum_{|E|\ge d}X_E\,K[x]\otimes L(E).
\]
\end{lem}
\begin{proof}
Given a nonzero $f$ on the left, set as many $X_i$ as possible
equal to zero while keeping $f$ nonzero. Write $E$ for the remaining
labels. On this section the coefficients belong to $L(E)$, so $|E|\ge d$.
We have set at most $R-2$ coordinates equal to zero.
The remaining $X_i$ are therefore pairwise nonproportional.
By maximality each divides $f$ on the section, and so does
their product $X_E$.

Divide it out, lift the coefficients in a basis of $L(E)$
and multiply back by $X_E$. Subtracting this term makes $f$
zero on the section. The factor $X_E$ ensures that no other
section with as many or more vanishing coordinates is affected.
Repeat, ending with the whole space. The reverse inclusion
is immediate.
\end{proof}

\subsection{Two families of hyperplanes}
Let $B_i$, $i\in T$, be linear forms in general position in
$S\ge1$ other variables. Use an exterior basis $e_i$ on $T$.
For $I=\{i_1<\cdots<i_t\}$ write
$e_I=e_{i_1}\wedge\cdots\wedge e_{i_t}$.
Contraction by the $B_i$ is the operator
\[
 D e_I=\sum_{a=1}^t(-1)^{a-1}B_{i_a} e_{I-i_a}.
\]
It acts linearly over the polynomial ring and $D^2=0$.
We call $f$ closed if $Df=0$, and a boundary if $f=Dg$.
In this case $g$ is a primitive of $f$. Exactness in degree
$t$ means that every closed $t$-form is a boundary.

Attach a factor $X_i$ to every position $e_i$. We sometimes
require in addition the factors at a fixed set $J$ of labels
in every coefficient. Thus $X_{I\cup J}$ must divide the
coefficient at $e_I$, each label counted once. Contraction
at $i$ removes its exterior position but leaves its factor
in the coefficient. All polynomial degrees below are taken
on homogeneous components in each group of variables.

\begin{lem}\label{lem:kos}
Suppose $t\ge1$ and $N\le R+S+t-2$. With the factors
required above, $D$ is exact in exterior degree $t$ if
the polynomial degree in $x$ is greater than $t+|J|$ and
that in the other variables is positive.
\end{lem}
\begin{proof}
First take $J=\varnothing$. Dividing each coefficient
by $X_I$ changes $D$ to contraction by $(X_i B_i)$.
We need exactness in positive polynomial degrees in
both sets of variables. This is \cite[Lemma~4.2]{CHWZ}.
Here is a proof using Lemma~\ref{lem:support}.

Write $\partial$ for the new contraction.
Suppose first that $\partial f=0$ and $f$ is independent
of $x$. Multiply each component $f_I$ by
$B_I=\prod_{i\in I} B_i$. The resulting form is killed by
contraction by $(X_i(x))$ for every $x$. It therefore lies
in the $t$th exterior power of the space of relations among
the $X_i$, as we see by completing a basis. A nonzero such
form needs at least $R+t$ labels. Lemma~\ref{lem:support}
applied to the $B_i$ with $d=R+t\ge N-S+2$ gives
\begin{equation}\label{eq:pure}
                 f\ne0\quad\Longrightarrow\quad
                 t+\deg_B f\ge R+t .
\end{equation}

We argue by induction on $R+S$. There is nothing to prove
if $N<t$. For $R=1$, apart from a common variable we have
ordinary Koszul contraction by linear forms, either independent
or spanning. For independent forms, change coordinates to make
them variables. The complex is a tensor product over $K$ of
the two-term complexes for multiplication by a variable, with
a polynomial factor for the unused variables. Its homology is
concentrated in exterior degree zero. For spanning forms we may
take a basis and change the remaining entries to zero. The extra
exterior generators then have zero differential, but the homology
has polynomial degree zero. This proves the assertion in both
cases, since the common variable divides each coefficient and
we can remove one copy in taking a primitive. The case $S=1$ is the same.

By symmetry take the two degrees $a,b$ of a closed form $f$
to satisfy $a\ge b>0$. Choose a label $o$. On $X_o=0$,
discard the components containing $o$. This gives a closed
form with one fewer label and one fewer variable. By induction
we can lift a primitive and subtract its boundary. Now $X_o$
divides all components off $o$.

Next put $B_o=0$, again discarding $o$. Divide the remaining
components by $X_o$. If $a>1$ apply induction once more, and
multiply the lifted primitive by $X_o$ before subtracting its
boundary. If $a=1$ then $b=1$ and the divided form is already
zero by \eqref{eq:pure}, since $R\ge2$.

Now $X_o B_o$ divides every component off $o$. Hence
$(e_o\wedge f)/(X_o B_o)$ is a polynomial primitive of $f$.

Return to $D$. For arbitrary $J$, divide by $X_J$. Now
only $X_{I-J}$ is required at $I$, and the degree in $x$
is greater than $t$. If $o\in J$ we need only the second of
the two restrictions. Put $B_o=0$ and discard $o$.
The result is zero if $S=1$. Otherwise apply the divided
assertion for $J-o$ by induction on $|J|$, since $N$ and $S$
both drop by one. Lift its primitive, keeping the specified
factors, and subtract its boundary. Now $B_o$ divides every
coefficient off $o$, and $e_o\wedge f/B_o$ is a primitive
in the divided complex since $e_o$ requires no $X_o$.
Multiplication by $X_J$ restores the original factors.
\end{proof}

\section{The missing factors}\label{sec:lift}

Fix two omitted labels $i,o$. To put $w_i$ in $\ker L_o$ we
need to use a nonzero product which omits them both. We begin
by expressing the vanishing of a single product as a question
of exactness. We shall then see how to retain the two labels
while allowing the other omissions to vary.

\subsection{One product}
We first ask how to tell whether $P_E=0$ for a single set
of labels $E$. If $E$ contains
a basis $H$, take the $X_i$ for $i\in H$ as coordinates.
Multiplication by $X_H$ modulo cubes keeps precisely the
square-free monomials. Thus
\[
                 P_E=0\quad\Longleftrightarrow\quad
                 X_{E-H}\in(X_i^2:i\in H).
\]
This is a boundary condition. On the labels of $H$ the image
of exterior multiplication by $\sum X_i^2 e_i$ in degree $R$
is just the ideal on the right.

Can we do this simultaneously for every basis? Multiplying
by $X_H$ suggests attaching to each $e_i$ its factor $X_i$.
This changes the squares to cubes. The advantage is that
the cubes are linear combinations of just $R$ of them.

On a set $T$ of at least $R$ labels put
\[
      \rho_\nu=\sum_{i\in T} w_{\nu i}e_i,\qquad
      \rho=\rho_1\wedge\cdots\wedge\rho_R,\qquad
      A=\sum_{i\in T}X_i^3 e_i=\sum_\nu x_\nu^3\rho_\nu .
\]
For $E\subseteq T$ require the coefficient at $H$ of an
exterior form to be divisible by $X_{H\cap E}$. This condition
is preserved by exterior multiplication by $A$, which we
write simply as $f\mapsto Af$. Since $A^2=0$, in each exterior
degree we can take the quotient of the kernel by the image from
the preceding degree. We shall compute this cohomology up to the
first degree where it can be nonzero.

\begin{prop}\label{p:phi}
With these divisibilities, exterior multiplication by $A$ is
exact below degree $R$. In degree $R$ reduction modulo cubes
identifies its cohomology with
\[
                     \left(\bigcap_{i\in E}(X_i)\right)\rho
                      \quad\text{over }B .
\]
\end{prop}
\begin{proof}
With no divisibilities this is the Koszul complex on the
$x_\nu^3$ with zero entries appended, as one sees by completing
the $\rho_\nu$ to a basis. Thus in degree $R$ every closed form
reduces to $p\rho$ for some $p\in B$.

Start with $R$ labels. Removing the required factors gives the
Koszul complex on the independent coordinates $X_i$ raised to
the second power for $i\in E$ and the third power otherwise.
The tensor product of the one-variable complexes for these
powers is exact below degree $R$. In degree $R$, putting back
$X_E$ identifies its cohomology with
$\bigcap_{i\in E}(X_i)$ in $B$, by inspection of monomials.

If there are more than $R$ labels and $E\ne\varnothing$,
choose $i\in E$. Write $A'$ for the sum with label $i$ omitted.
A form $g+X_i e_i\wedge h$ is closed precisely when
\[
                    A'g=0,\qquad A'h=X_i^2 g .
\]
Here $g,h$ use just the other labels with their required factors.
If $g$ is a boundary, subtract a boundary to make it zero.
In degrees at most $R$, $h$ is then closed in degree less
than $R$, hence is a boundary by induction. This proves
exactness below $R$ and shows that restriction to the other
labels is injective on cohomology in degree $R$.

Restriction preserves the scalar $p$. The second equation
says that the class of $g$ lifts precisely when $X_i^2 p=0$
in $B$, by induction. Taking $X_i$ as a coordinate, we see
that this means exactly $p\in(X_i)$.
\end{proof}

In particular take $T=E$. Write $M_X$ for the map of exterior
algebras given by $e_i\mapsto X_i e_i$. This identifies the
complex for $\alpha=\sum_{i\in E}X_i^2 e_i$ with the one in
the proposition, since $M_X(\alpha)=A$. We recover exactness
below degree $R$ \cite[Lemma~5.3]{CHWZ} and obtain the isomorphism
\begin{equation}\label{eq:phi}
      \Phi\colon H^R(\alpha)\longrightarrow
         \bigcap_{i\in E}(X_i)\ \subset B,\qquad
      [g]\longmapsto\frac{X_H g_H}{\det(w_H)}
                          \pmod{(x_1^3,\ldots,x_R^3)} .
\end{equation}
Indeed $M_X g=\Phi([g])\rho$ modulo cubes. Reading the
coefficient at any ordered basis $H$ gives \eqref{eq:phi}.

In $B$ we have $(X_i)=\operatorname{Ann}(X_i^2)$. Hence
the image is the annihilator of the ideal $I=(X_i^2:i\in E)$.
This is also the orthogonal complement of $I$ for the perfect
pairing of Section~\ref{sec:products}. Indeed, if
$\topc(pI)=0$, then $\topc(pfQ)=0$ for every $f\in I$ and
$Q\in B$, so $pf=0$. Put $A_E=B/I$ and grade
$H^R(\alpha)$ by the polynomial degree $a$ of its coefficients.
As $\Phi$ raises degree by $R$, we have
\begin{equation}\label{eq:graded}
       H^R(\alpha)_a\simeq (A_E)_{R-a}^*,\qquad
       [g]\longmapsto\bigl(Q\longmapsto\topc(\Phi([g])Q)\bigr),
\end{equation}
with negative graded pieces understood to be zero.

Which class gives our product? We can solve $M_X\omega=X_E\rho$
even before reduction. Since $A\wedge\rho=0$, the solution
is closed. Thus
\begin{equation}\label{eq:testproduct}
             \omega_H=\det(w_H)\,X_{E-H},\qquad
                           \Phi([\omega])=P_E .
\end{equation}
In particular $P_E=0$ precisely when $\omega$ is a boundary.

A primitive tells us more. Suppose $A L=X_E\rho$ with
the required factors. For $o\in E$ let $\iota_o$ denote
contraction at $e_o$. Contract and divide by $X_o$ to get
\[
         X_{E-o}\iota_o\rho
             = X_o^2 L-A\left(\frac{\iota_o L}{X_o}\right)
             \equiv X_o^2 L\pmod{(x_1^3,\ldots,x_R^3)} .
\]
Thus the same $L$ gives every product with one factor removed.
For the product omitting $o$ only the restriction of $L$ to
$X_o=0$ matters. In the notation of Section~\ref{sec:tests}
take $X_i=x_i$ and use their coordinatewise cubes in the
determinant. For $E=\Om-J$, $|J|=h-1$, this recovers all
the $T_{J+o}$, since the functional \eqref{eq:graded}
for $E-o$ on products of $s$ linear forms is $T_{J+o}$.

\subsection{When no label is omitted}
First suppose $R=2m$. There is only one product to consider.
By \eqref{eq:testproduct} we want $X_\Om\rho$ to be in the
image of multiplication by $A$.

On all the labels take $D e_i=V_i(v)$, and attach $X_i$
to each position $e_i$ as in Lemma~\ref{lem:kos}. Write
$V_i=V_i(v)$. By the two identities \eqref{eq:frob},
\[
                A=\sum_i X_i^3 e_i,\qquad
                U=\sum_i X_i V_i^{m-1}e_i
\]
are closed under $D$. In particular $D(Af)=-A Df$.

How can we use $U$ to get the product? Starting with $H_0=U$,
solve successively
\begin{equation}\label{eq:chain}
                          A H_d=D H_{d+1}.
\end{equation}
Each step adds two exterior positions and three degrees
in $x$, and uses up one ordinary factor in $v$. Indeed
$A H_d$ is closed, since $A^2=0$. It has $2d+2$ positions
and degree $1+3(d+1)$ in $x$. Thus Lemma~\ref{lem:kos}
applies until we run out of ordinary factors.

Now multiply $H_{m-1}$ by $A$ once more. The result is closed
and has $2m$ positions, degree $1+3m=q+1$ in $x$ and no $v$
in its coefficients. Thus it is killed by contraction by
every row of the $v_i$. Its positions must lie in the space
of relations on the $V_i$, which has dimension $R=2m$ and
volume element $\rho$. Every coefficient of $\rho$ is nonzero,
so the multiplier contains every $X_i$. We have obtained
\[
                       A H_{m-1}=\lambda X_\Om\rho
                              \qquad(\lambda\in K).
\]
Why is $\lambda$ nonzero? If it were zero, $H_{m-1}$ would
lie in $\im A$ by Proposition~\ref{p:phi}. Read
\eqref{eq:chain} backwards, as in \eqref{eq:back}. If
$H_{d+1}=AP+DQ$, then $A(H_d+DP)=0$, whence
$H_d\in\im A+\im D$ by exactness below $R$. We would
obtain $U\in\im A+\im D$. This is impossible. A multiple
of $A$ needs three factors in $x$, and the boundary of a
two-form needs two. We have just one.

This proves the required vanishing for $R=2m$. If $R<2m$,
the very same calculation ends in zero. There is no room
for $2m$ independent relations. The number of positions
we must take out is exactly the number $c=2m-R$ of omitted
labels.

\subsection{Keeping track of the omitted labels}
Henceforth $c\ge2$. Write $\rho_E$ for the volume form $\rho$
on the labels in $E$. It is the restriction of $\rho_\Om$ obtained
by setting $e_i=0$ for $i\notin E$. Thus multiplying
$M_X\omega=X_E\rho_E$ by $X_{\Om-E}$ gives the restriction to
$E$ of a single form $X_\Om\rho_\Om$. We must still remember
which factors we supplied.

The first step in \eqref{eq:chain} gives a three-form
of degree four in $x$. Setting one position aside would
leave a two-form. If closed, it would already be a boundary
by Lemma~\ref{lem:kos}, even with that label required.
Setting two aside leaves a one-form, just outside the range
of the lemma. We keep their labels $i,j$ and record the
other $c-2$ positions in a second copy of the exterior algebra.

Take two vector variables $y,v$ in $K^k$ on $T=\Om$.
We shall also use $T=\Om-o$, restricting $y$ to $\ker V_o$
and leaving $v$ free. In both cases, with $N=|T|$, the
$V_i(y)$ have rank $N-R$. By \eqref{eq:frob} their space of
relations $W$ has basis $\rho_1,\ldots,\rho_R$.

Use the exterior algebra on the two sets of generators
$e_i(y),e_i(v)$, $i\in T$, with polynomial coefficients.
In a component with set of labels $I$ we
require the factor $X_I$, counting each label just once even
if it occurs in both copies. As in Lemma~\ref{lem:kos}, if
a set $M$ is required throughout we use $X_{I\cup M}$.
Write $\cM_t(M)$ for the resulting space of $t$-forms,
omitting $M$ if empty and writing, for example,
$\cM_t(i,j)$ for $M=\{i,j\}$.

We count an exterior position $e_i(y)$ as one degree
in $y$, and similarly for $v$. Thus for a $t$-form with
$\deg_v=a$ and $\deg_y=b$ the ordinary degree in $y,v$
is $a+b-t$. Define a contraction $D$ and two one-forms
by the rules
\[
       D e_j(u)=V_j(u),\qquad A_u=\sum_{j\in T} X_j^3 e_j(u)
                                  \qquad(u=y,v).
\]
Write $D=D_y+D_v$, where each summand contracts only the
positions in the indicated copy. Both contraction and exterior
multiplication by $A_u$ preserve the required factors.
Contraction preserves all three degrees, while exterior
multiplication by $A_u$ adds three in $x$ and one in $u$.
By \eqref{eq:frob}, $D A_y=0$ and, on the full set, $D A_v=0$.

Put $A=A_y$. Fix a monomial in the $v$ positions and let
$J$ be the union of its labels and $M$. After division by
$X_J$, the $y$ positions require factors precisely at the
labels outside $J$. We have just the complex of
Proposition~\ref{p:phi} with $E=T-J$. Hence
\begin{equation}\label{eq:join}
       A\text{ is exact below exterior degree }R\text{ in the }y\text{ copy}.
\end{equation}
In degree $R$, division by $X_J$ followed by reduction modulo
cubes gives the obstruction.

Linear substitutions among the arguments act also on the
exterior positions. For instance $v\mapsto v+uy$ sends
$e_j(v)$ to $e_j(v)+u e_j(y)$. This respects the required
factors and commutes with $D$ and, since $y$ stays fixed,
with $A$.

\subsection{When all positions are occupied}
Suppose a $D$-closed form $f$ has no ordinary variables left
except $x$. Let $W_v$ denote the relations among the $V_i(v)$,
so $W_v=W$ on $\Om$. The two parts $D_y,D_v$ of $D$ vanish separately on $f$,
since they introduce independent variables. As in the case
$R=2m$, the positions in each copy lie in the corresponding
space of relations. Thus before requiring the $X_i$ factors
the kernel with $\deg_y=b$, $\deg_v=a$ is
\begin{equation}\label{eq:splitcopies}
           K[x]\otimes\bigwedge^b W\otimes\bigwedge^a W_v .
\end{equation}

How many factors in $x$ does this require? If $b>0$, the $y$
copy alone needs $b$ independent relations on the support of
a nonzero $f$. Thus the support has size at least $N-R+b$.
For $b\ge2$ apply Lemma~\ref{lem:support}, grouping together
components with the same set of labels. We obtain
\begin{equation}\label{eq:cost}
                         N-\deg_x f\le R-\deg_y f .
\end{equation}
Each degree short of $R$ in $y$ allows the loss of at most
one factor in $x$.

On the full set $\Om$ we want the $R$ positions of
$\omega$ and $c-2$ positions for the remaining omitted
labels. Thus we take
\begin{equation}\label{eq:goal}
       t=R+c-2=2m-2,\qquad \deg_x=N,\qquad b=R,\quad a=c-2.
\end{equation}
Now the $y$ copy requires all $N$ labels, so $X_\Om$ divides
the form. This exhausts the degree in $x$. Since $\rho(y)$
spans $\bigwedge^R W$, we have the isomorphism
\begin{equation}\label{eq:tensor}
       \bigwedge^{c-2}W\ \simeq\ \ker D\ \text{in \eqref{eq:goal}},
       \qquad \theta\ \longmapsto\ X_\Om\,\rho(y)\wedge\theta(v).
\end{equation}
Requiring two particular labels throughout has no effect
on this space. It matters when we ask which of these
forms are in the image of $A$.

\subsection{Testing a pair of omitted points}
Fix two distinct labels $i,o$. We shall use \eqref{eq:tensor}
for this pair alone. For $\theta\in\bigwedge^{c-2}W$ write
\[
              \mathcal Z=X_\Om\,\rho(y)\wedge\theta(v).
\]
Suppose $\mathcal Z=A Q$ with $i,o$ required throughout.
Choose distinct $i_3,\ldots,i_c$ outside the pair and put
$J=\{i,o,i_3,\ldots,i_c\}$. Read the coefficient at the $v$
positions $i_3,\ldots,i_c$. Every contributing entry of $Q$
contains $X_J$, since $A$ inserts only in the $y$ copy.
Divide by $X_J$ \emph{before} reducing modulo cubes.
All the cubes supplied by $A$ are still present. As
$\rho(y)\ne0$, this gives
\begin{equation}\label{eq:prod}
                 P_{\Om-J}\,\theta(w_{i_3},\ldots,w_{i_c})=0 .
\end{equation}
Here $w_j$ acts on $W$ by taking the coordinate at $j$.
For $c=2$ the value of $\theta$ is simply a scalar.

\begin{prop}\label{p:one}
Suppose $P_{\Om-J}\ne0$ for a $c$-set $J$. For any two
distinct $i,o\in J$ and any $\theta\in\bigwedge^{c-2}W$,
\[
    X_\Om\,\rho(y)\wedge\theta(v)\in A\cM_{2m-3}(i,o)
                     \quad\Longrightarrow\quad \theta=0 .
\]
\end{prop}
\begin{proof}
For $c=2$ this follows at once from \eqref{eq:prod}.
For $c>2$ we use the freedom of choice given by
Lemma~\ref{lem:exchange}.
Keep $i,o$ fixed. If $\theta\ne0$, start with arguments on
which it is nonzero. Replace the other $c-2$ labels of $J$
in turn, using the new column as the corresponding argument
of $\theta$. At each step at least $R+1$ choices preserve the
nonzero product. Their columns span $K^R$, so one
can keep both the product and the value nonzero. This contradicts
\eqref{eq:prod}.
\end{proof}

This explains the use of a pair. If $o$ is fixed, the test
for $i,o$ can be made for each $i$ separately. We shall
construct a form $\mathcal Z$ for this pair and read its
vanishing back through the construction to obtain $L_o(w_i)=0$.
To do this we first need to know when the successive equations
$DH_{d+1}=AH_d$ can be solved with both labels required.

\subsection{Setting \texorpdfstring{$y=0$}{y=0}}
Write $f_0$ for the result of setting $y=0$ in the coefficients
of $f$ while retaining the exterior positions $e_i(y)$. Since
$D_y$ introduces an ordinary $y$, we have $(Df)_0=D_v f_0$.
In the range we need, this restriction detects every obstruction.

\begin{lem}\label{lem:spare}
Let $f\in\cM_t(M)$ be homogeneous and $D$-closed, of $y$-degree
$b$ and positive ordinary degree $d$ in $y,v$. Suppose
\[
             \deg_x f>t+|M|,\qquad t-b\ge N-R-k+1 .
\]
Then $f$ is a $D$-boundary if and only if $f_0$ is a
$D_v$-boundary. In testing $f_0$ we need only the factors
attached to the exterior $v$ positions. If the second
inequality is strict, both conditions hold automatically.
\end{lem}
\begin{proof}
Put $\delta=N-R-k+1$. The same inequality will be useful
in two ways. For $r>\delta$ we have
\[
                  N\le R+k+r-2,\qquad k+r\ge N-R+2 .
\]
Consider a $D_v$-closed form with $r$ exterior $v$ positions,
$J$ required, and $x$-degree greater than $r+|J|$.
If an ordinary $v$ remains, the first inequality gives a
primitive by Lemma~\ref{lem:kos}. Otherwise the $r$ positions
lie in the $r$th exterior power of the relation space and need
at least $k+r$ labels. The second inequality lets us apply
Lemma~\ref{lem:support}. We obtain a sum of $X_E$ times
closed forms on sets $E\supseteq J$ of size at least $k+r$.

Both descriptions apply on $X_l=0$ after deleting $l$, since
$N$ and $R$ drop together. In particular, a closed form there
lifts to a closed form here. In the first case lift a primitive
and take its boundary. In the second lift the multiples of
$X_E$ directly, since the relations are independent of $x$.
In both cases lift only the polynomial multipliers of the
required factors.

\lead{At $y=0$}
Necessity follows from $(Df)_0=D_v f_0$. Conversely, fix the
exterior $y$ positions in $f_0$ and let $J$ be their labels
together with $M$. The coefficient has $r=t-b\ge\delta$
exterior $v$ positions and $r+|J|\le t+|M|$. Write it as
$D_vQ$ by hypothesis, or automatically if $r>\delta$.

To restore the factors at $J$, suppose those at $J'\subsetneq J$
are already present in $Q$. Set $X_l=0$ for $l\in J-J'$.
Then $Q$ loses its positions at $l$ and becomes closed,
since $X_l$ divides $D_vQ$. Now $Q$ has $r+1>\delta$
positions and $\deg_x Q>r+1+|J'|$. Subtract a closed lift
as above, keeping $J'$ required and using no position at $l$.
All entries are now divisible by $X_l$. Since the distinct
linear factors are pairwise coprime, this restores the requirement
at $l$ as well. Continue until all of $J$ is required.

\lead{Higher powers of $y$}
We can now write $f_0=D_vL$ with all factors in place.
Subtract $DL$. If the first remaining part $g$ has ordinary
$y$-degree $j>0$, then $D_vg=0$ and the number of exterior
$v$ positions is $r=t-b+j>\delta$. For $j<d$ an ordinary $v$ remains.
Adjoining the $b-j$ exterior $y$ labels to $M$ gives
$r+|J|\le t+|M|$ again, so we can repeat the subtraction.

At $j=d$ no ordinary $v$ remains. The remainder is killed by
$D_v$ and $D_y$ separately, as their outputs have different
ordinary $v$-degrees. Apply the support argument to the two
equations together, grouping entries by the union of their labels
with $M$. Each nonzero solution requires at least $k+r$ labels,
since its $r$ positions in the $v$ copy lie in the exterior
power of the relation space. On each resulting set $E$, the
forms $V_i(y),V_i(v)$ span all the variables in $y,v$.
Ordinary Koszul contraction is exact in positive polynomial
degree. Multiplying the primitives by $X_E$ supplies every
required factor.
\end{proof}

In the $v$ copy alone take a closed one-form $P$ on $\Om$
or a scalar $P$ on $\Om-o$, of positive ordinary $v$-degree.
For $f=AP\in\cM_t(M)$ with $\deg_x f>t+|M|$ we have
$f_0=f$ and $t-b=N-R-k+1$. Its entries at the $e_l(y)$ are
$X_l^3P$. Since the $X_l^3$ span the coordinate cubes, we get
\begin{equation}\label{eq:first}
         AP\in D\cM_{t+1}(M)\quad\Longleftrightarrow\quad
         x_\nu^3P\in D_v\cM_t\quad(1\le\nu\le R).
\end{equation}

\section{Two omitted points}\label{sec:terminal}

We return to \eqref{eq:aim}. Fix $o$ and a second label $i$.
To prove $L_o(w_i)=0$ when $i$ and $o$ are both omitted from
a nonzero product, we seek a form to which
Proposition~\ref{p:one} applies. Its degrees are prescribed by
\eqref{eq:goal}. We can therefore work backwards to find the
degrees of the form with which to begin.

From a one-form it takes $m-2$ steps of \eqref{eq:chain}
and a final multiplication by $A=A_y$ to reach the $2m-2$
positions of \eqref{eq:goal}. This accounts for $3(m-1)$
of the $q+1$ factors in $x$. We need a closed one-form of
degree \emph{four} in $x$ and ordinary degree $m-2$ in $v$.

\subsection{The first primitive}
We have met these degrees already. Take the first step
of \eqref{eq:chain} on $\Om$, with $v$ in place of $y$,
\begin{equation}\label{eq:gp}
                       DG=A_v U,\qquad
             U=\sum_i X_i V_i^{m-1}e_i(v).
\end{equation}
Write $\iota_i$ for contraction at $e_i(v)$. Removing two
positions from $G$ gives a one-form with the corresponding
factors $X_i,X_j$ still present. It need not be closed, but
the coefficient of $e_i(v)$ in $U$ is a boundary at its
\emph{own} label. Indeed,
\[
    X_i V_i^{m-1}=D C_i,\qquad C_i=X_i V_i^{m-2}e_i(v).
\]
Contracting \eqref{eq:gp} twice gives
$D(\iota_i\iota_jG)=X_j^3 D C_i-X_i^3 D C_j$, so the one-form
\begin{equation}\label{eq:twoforms}
       F_{ij}=\iota_i\iota_jG+X_i^3 C_j-X_j^3 C_i
\end{equation}
is closed, has $i,j$ required throughout and is alternating in $i,j$.
\lead{The exponent in the first form}
This correction explains the exponent in $U$. For a
closed form $\sum X_i f_i(v)e_i(v)$ to admit the same
correction we ask that $V_i\mid f_i$. Thus $p_i=V_i f_i$
satisfy $\sum X_i p_i=0$ and $V_i^2\mid p_i$. If the $p_i$
are homogeneous of the same degree $d\le m$, this forces
$p_i=\lambda V_i^m$ for a common scalar $\lambda$, zero if $d<m$.

To see this, set any $k-2$ of the $V_i$ equal to zero.
On the resulting projective line the remaining $R+2$
forms have distinct zeros. Since $R+2\le q$, we can
choose a coordinate $Z$ over $\F_q$ in which all are
finite. Write $V_i=\lambda_i(Z-t_i^3)$. By \eqref{eq:frob}
the relations among the remaining $X_i$ have basis
$(\lambda_i^m)$ and $(\lambda_i^m t_i)$. Thus
$p_i=\lambda_i^m(a(Z)+t_i b(Z))$ with $\deg a,\deg b\le d$.
Since $Z^m\equiv t_i\bmod (Z-t_i^3)^2$, the polynomial
$a(Z)+Z^m b(Z)$ has $R+2$ double zeros. Its degree is
at most $2m$, so it vanishes identically. Hence $b$ is
constant and $p_i=-bV_i^m$ on this line.

Exchanging one label gives two lines meeting where $k-1$
forms vanish, so the constants agree. These points determine
every form of degree $d$. Among $k-1+d$ labels the products
of $d$ distinct forms are dual, up to scale, to evaluation
at the complementary intersections.

\lead{Reading one coefficient}
Fix $o\in M$ and let $P\in\cM_1(M)$ on $\Om$ be closed in
the $v$ copy, of $x$-degree greater than $1+|M|$ and ordinary
$v$-degree at least one. Write
\[
   P=X_o\bigl(p\,e_o(v)-Q\bigr),\qquad
   T=\Om-o,\quad \tau=V_o(v),\qquad
   I_o=(X_iV_i(v):i\in T)\subset K[x,v].
\]
On $T$ the scalar $D_v$-boundaries form precisely the ideal $I_o$. We claim that
\begin{equation}\label{eq:read}
           D_vQ=\tau p,\qquad
           P\in D_v\cM_2(M)\quad\Longleftrightarrow\quad p\in I_o .
\end{equation}
The first equality is closedness. If $P=D_v L$ with $o$ required,
then $p=D_v(-\iota_o L/X_o)$. Conversely, suppose $p\in I_o$.
We can write $p=D_vL'$ on $T$ with the factors at $M-o$ required.
Indeed $p$ already has these factors. Apply Lemma~\ref{lem:spare}
to this scalar on $T$ with $t=b=0$ and $N-R-k+1=0$.
Its $x$-degree is greater than $|M|$ and its $v$-degree is positive.

Subtract $D_v(-X_o e_o(v)\wedge L')$ from $P$ to clear the
entry at $o$. Divide by $X_o$. The remaining closed one-form
has $R+k-1$ labels and $x$-degree greater than $1+|M-o|$,
so Lemma~\ref{lem:kos} gives a primitive with $M-o$ required.
Multiplying it by $X_o$ finishes the proof.

Take $P=F_{io}$. The double contraction in \eqref{eq:twoforms}
leaves no position at $o$, so
\begin{equation}\label{eq:entry}
                      p=X_i^3\tau^{m-2}.
\end{equation}
Thus we have arrived at the map \eqref{eq:Lo}. For $i\ne o$
the coefficient in \eqref{eq:entry} gives
\begin{equation}\label{eq:class}
      L_o(w_i)=0 \quad\Longleftrightarrow\quad
             F_{io}\in D_v\cM_2(i,o).
\end{equation}
In particular the answer is independent of the choice of $G$.
The exponent $m-2$ comes from writing the coefficient
$X_o V_o^{m-1}$ of $U$ as $D_v C_o$. The linearity in $w_i$
comes from cubing the coefficients of $X_i$.

To start the equations $DH_{d+1}=AH_d$ with $H_0=F_{io}$,
we must test whether $AF_{io}$ is a boundary. By \eqref{eq:first}
we may do this one cube at a time. Multiplication of
\eqref{eq:entry} by another cube gives two interchangeable
factors, while the original pair is alternating.

\begin{lem}\label{lem:sym}
For every $l$, $X_l^3 F_{ij}$ is a $D$-boundary with
$i,j,l$ required throughout.
\end{lem}
\begin{proof}
For distinct $i,j,l$ the entry of $X_l^3 F_{ij}$ at $j$
after division by $X_j$ is $X_l^3 X_i^3 V_j^{m-2}$.
By \eqref{eq:read} the class is symmetric in $l,i$ and
alternating in $i,j$. A three-cycle therefore changes its sign.
Since the cycle has odd order, the class is zero.
For $l=i$ or $j$ use the fact that the cubes with labels
outside the pair span all the cubes.
\end{proof}

\subsection{One degree earlier}
The same coefficient explains the first assertion in
\eqref{eq:aim}. On $T=\Om-o$, the equality $D_vQ=\tau p$ in
\eqref{eq:read} gives
\[
                  X_i^3\tau^{m-1}\in I_o\qquad(i\ne o).
\]
The $X_i^3$ with $i\ne o$ span the coordinate cubes. Thus
\eqref{eq:first} makes $A\tau^{m-1}$ a $D$-boundary on $T$.
If $L_o$ were zero, the very same conclusion would hold one
degree earlier, with $\tau^{m-2}$ in place of $\tau^{m-1}$.
We prove that this is impossible.

\begin{prop}\label{p:lift}
Take $v\in K^k$ and $y\in Y=\ker V_o$. On $T=\Om-o$ the
least degree of a nonzero homogeneous polynomial $\phi(v)$
for which $A\phi$ is a $D$-boundary is $m-1$.
\end{prop}

\lead{Two applications of the same calculation}
On $\Om$ start
with $H_0=F_{ij}$, keeping $i,j$ required throughout.
On $\Om-o$ start with $H_0=\phi(v)$ of degree $m-2$,
assuming that $A\phi$ is a boundary. We shall obtain the
form in \eqref{eq:tensor} in the first case and prove $\phi=0$ in
the second.

In the first case $D H_1=A H_0$ follows from
\eqref{eq:first} and Lemma~\ref{lem:sym}, since the $X_l^3$
span the coordinate cubes. In the second case it is our
hypothesis. Each further step uses one ordinary factor in $y,v$.
For clarity, the degrees of $A H_d$ in the two calculations are
as follows. Here $t$ counts the exterior positions and $b$ is
the total $y$-degree, including these positions.
\[
 \begin{array}{c|cccc}
 & t& b& \deg_x &\text{ordinary degree in }y,v\\ \hline
 \Om &2d+2&d+1&3d+7&m-2-d\\
 \Om-o&2d+1&d+1&3d+3&m-2-d
 \end{array}
\]
In the first row two labels are required and $t-b=d+1$.
In the second none is required and $t-b=d$. Thus for
$1\le d\le m-3$ both inequalities of Lemma~\ref{lem:spare}
are strict. Since $A^2=0$ and $DA=-AD$, each $AH_d$ is closed,
and we can continue until all $m-2$ ordinary factors are used up.

The last form $A H_{m-2}$ belongs to $\ker D\cap\im A$.
It has $y$-degree $m-1$ and coefficients depending only
on $x$. From $F_{ij}$ we obtain $2m-2$ positions and
$x$-degree $4+3(m-1)=q+1$, as in \eqref{eq:goal}.
From $\phi$ the degree in $x$ is $q-3$, three less
than the number of labels now in use.

\subsection{The last form}
In both calculations there are $m-1$ positions in $y$.
To reach $R$ we must transfer
$e=R-(m-1)=s+1=m+1-c$ positions from $v$ to $y$.
Since $2\le c\le m-1$, we have $2\le e\le m-1$.
Following \cite[Section~5]{CHWZ}, make the substitution
\begin{equation}\label{eq:exchange}
                     Q_u(y,v)=Q(y,v+uy)
\end{equation}
throughout the chain, including the exterior positions. This
commutes with $D$ and $A$. The coefficient of $u^a$ gains
$a$ degrees in $y$ and loses the same number in $v$.

For $F_{ij}$ take $[u^e]$. This leaves $c-2$ positions in
$v$, just as in \eqref{eq:tensor}. For $\phi$ we are three
factors short in $x$, so \eqref{eq:cost} forces the last form
to vanish in $y$-degrees $R-2,R-1,R$. We have a choice of
three consecutive exponents. Take the one divisible by three,
\[
                    a=3\lfloor e/3\rfloor\in\{e-2,e-1,e\}.
\]
Since $3\mid m$ and $e\le m-1$, we have $0\le a\le m-3$.
This choice will allow us to undo the substitution.

\lead{Reading backwards}
Suppose the chosen coefficient of the last form is zero.
For $\phi$ this has just been proved. For $F_{ij}$ we shall
invoke the hypothesis on the omitted pair. Write $H'_d$ for the
chosen coefficient after substitution. The equations are still
$AH'_d=DH'_{d+1}$. Every input has total $y$-degree at most
$m-2+e=R-1$, so \eqref{eq:join} applies. Starting with
$AH'_{m-2}=0$, we obtain $H'_d\in\im A+\im D$ successively.
Indeed if $H'_{d+1}=AP+DQ$, then $A(H'_d+DP)=0$.

In the first calculation go back to $F_{ij}$. In the
second stop at $B=H_1$. Neither can contribute a nonzero
term in $\im A$. For $F_{ij}$ a primitive would have
degree one in $x$ but would require two factors.
For $B$ it would have degree zero and would still have
one exterior position. Hence the coefficient we have
reached is a $D$-boundary.

\lead{Undoing the substitution}
Putting $y=v$ in $U(v+uy)$ would give
$(1+u)^m U=(1+u^m)U$, losing every intermediate coefficient.
Our new one-form has degree one less. Putting $y=v$ now gives
$(1+u)^{m-1}F_{ij}$, whose coefficient of $u^e$ is $(-1)^eF_{ij}$.

For $B$ keep the linear term at the diagonal. Restrict $v$ to $Y$,
denote restriction by a bar, and put $B_a(y,v)=[u^a]\bar B(y,v+uy)$.
We claim that
\begin{equation}\label{eq:retain}
                   [t]B_a(v+t y,v)=(-1)^a\bar B(y,v).
\end{equation}
Indeed $\bar B$ has bidegree $(1,m-2)$, counting exterior positions.
The two arguments contribute
\[
 [t]\,\bar B(v+t y,(1+u)v+ut y)
  =(1+u)^{m-3}\big((1+u)\bar B(y,v)+u[t]\bar B(v,v+t y)\big).
\]
Since $(1+u)^{m-3}=(1+u^3)^{m/3-1}$ and $3\mid a$, only the
constant term in the parentheses contributes at $u^a$, with
multiplier $(-1)^{a/3}=(-1)^a$. All substitutions act on the
exterior positions as well, so they commute with $D$ and preserve
the required factors. In particular, if $B_a$ is a boundary,
so is $\bar B$.

\begin{proof}[Proof of Proposition~\ref{p:lift}]
A nonzero example in smaller degree would give one in degree
$m-2$ by multiplication. Among nonzero $\phi$ of degree $m-2$
with $A\phi=DB$, choose one for which the multiplicity of $\tau$
as a factor is minimal. By \eqref{eq:retain}, $\bar B$ is a
boundary. Lift its primitive from $Y$ by extending the
polynomial coefficients in $v$, retaining their factors in $x$.
After subtracting this boundary the coefficients vanish on
$V_o(v)=0$, hence are divisible by $\tau$. The factors in $x$
are unaffected by this division. Thus $B=DQ+\tau B'$ as in
\cite[Proposition~5.1]{CHWZ}. Hence $A\phi=\tau DB'$ and
$\tau\mid\phi$. For any linear form $\ell$ independent of $\tau$,
$A(\ell\phi/\tau)=D(\ell B')$, contradicting minimality.
\end{proof}

\subsection{The omitted points lie in a hyperplane}
We can now prove both assertions of \eqref{eq:aim}. First, if
$L_o=0$, then $x_\nu^3\tau^{m-2}\in I_o$ for every $\nu$.
On $T=\Om-o$, \eqref{eq:first} says exactly that $A\tau^{m-2}$
is a boundary. This contradicts Proposition~\ref{p:lift}.

Next suppose $P_{\Om-J}\ne0$ for a $c$-set $J$ containing $o$.
We already know $L_o(w_o)=0$. For $i\in J-o$ start with $F_{io}$,
keeping $i,o$ required. By \eqref{eq:tensor} the coefficient
of $u^e$ in the last form is
\[
             X_\Om\,\rho(y)\wedge\theta(v),\qquad
                   \theta\in\bigwedge^{c-2}W.
\]
It is still a multiple of $A$ with both factors required.
Proposition~\ref{p:one} therefore gives $\theta=0$. Reading
backwards and then setting $y=v$ gives $F_{io}\in D_v\cM_2(i,o)$.
By \eqref{eq:class}, $w_i\in\ker L_o$.

Keep $o$ fixed and replace one other member of $J$. By
Lemma~\ref{lem:exchange} at least $R+1$ choices preserve the
nonzero product. Their columns would all lie in the same proper
subspace $\ker L_o$, whereas any $R$ form a basis.

This proves the desired vanishing for $c\ge2$. We proved it
for $c=0$ in Section~\ref{sec:lift}. For $c=1$ exchange the
two ranks, so that the new number of omissions is $m-2\ge2$.
The critical order is unchanged. In all cases \eqref{eq:long}
gives $j\le m$, and Proposition~\ref{p:lower} gives $j=m$.

\lead{Why duality is needed}
One might try setting aside just one position of $G$ when $c=1$.
Suppose one can correct the resulting two-form and run
\eqref{eq:chain} with this label required. All $2m-1=R$
positions would have to end up in $y$. Taking the highest
power of $u$ in the last form simply replaces every $v$ position
by a $y$ position, so we may put $v=y$ from the outset.
The closed two-form is then a boundary by Lemma~\ref{lem:kos}. If
$H_d=AP+DQ$, the next term satisfies $D(H_{d+1}+AQ)=0$.
While an ordinary factor remains this is again a boundary by
Lemma~\ref{lem:kos}. At the last input it is zero by
\eqref{eq:cost}, since it has $R-1$ positions but lacks three
factors in $x$. Thus the final multiplication by $A$ gives zero
even on a normal rational curve.

\lead{The ten-point arcs}
We can now see exactly what the calculation of
Section~\ref{sec:ten} measures. At $q=9$ we omit no point in rank six and two
in rank four. In rank four $e=2$, so \eqref{eq:retain}
uses the constant coefficient $a=0$. In rank five
$m=3$, $s=h=2$ and $c=1$ on both sides of the duality.
With two marks we have only four positions for a volume
form of degree five.

The map \eqref{eq:phi} still applies. Take $E$ to be
the nine finite labels.
By the duality calculation in Section~\ref{sec:ten} the $X_i$
are the finite columns of $G_{-\eta^3}$, with $t$ replaced by
$t^3$. Numbering the coordinates from zero as in
Section~\ref{sec:ten}, we get from \eqref{eq:testproduct}
and \eqref{eq:ten}
\[
          \Phi([\omega])=P_E=-\eta^3\,x_0x_1^2x_2^2x_3^2x_4^2 .
\]
For the ordinary curve $\omega$ is a boundary. For Glynn's arc
it represents a nonzero class.

\begin{proof}[Proof of the theorem]
Let $r=\min(k,q+1-k)$. By Lemma~\ref{lem:line} we may
pass to rank $r$. Rank two gives the whole projective line.
Sections~\ref{sec:quadratic}--\ref{sec:coefficients} apply
whenever $p\ge5$ or $3r\le q$. Over $\F_9$ the remaining ranks
$r=4,5$ give precisely the classes listed in Section~\ref{sec:nine}.

We are left with $q=3^b\ge27$ and $r>m=q/3$.
Both ranks lie between $m+1$ and $2m$. We have just proved
that the critical order is $m$, so the argument of
Sections~\ref{sec:tests}--\ref{sec:end} puts the arc on a
normal rational curve. If we extended scalars in proving this,
the reciprocal matrix still has rank two over $\F_q$.
Lemma~\ref{lem:line} therefore gives a parametrization over
$\F_q$ itself. Its $q+1$ distinct parameters
exhaust $\mathrm{PG}(1,q)$.
\end{proof}

\par\bigskip
\bookmarksetup{startatroot}
\section{Linear MDS codes}\label{sec:apps}
A linear $[N,k]$ code over $\F_q$, with $k\ge2$, has minimum
distance $N-k+1$ if and only if any $k$ columns of a generator
matrix form a basis. Such a code is called maximum distance
separable (MDS). Indeed the zero coordinates of a nonzero
codeword are the columns on a hyperplane, and some hyperplane
contains any prescribed $k-1$ columns. Row operations change the
choice of basis.
Permuting and rescaling the columns gives monomial equivalence.
The matrix $V_{q,k}$ with nonzero column weights generates a
projective generalized Reed--Solomon code
\cite[eq.~(1)]{beelen-et-al}, extending the construction of
Reed and Solomon \cite{reed-solomon}.

\begin{cor}
For odd $q$ and $2\le k\le q-1$, every linear $[q+1,k]$ MDS
code over $\F_q$ is monomially equivalent to a projective generalized
Reed--Solomon code, apart from the single class represented by
$G_\eta$ in \eqref{eq:glynn} when $(q,k)=(9,5)$.
\end{cor}

For odd $q$ of characteristic $p$, Fan \cite[Theorem~1.1]{fan}
proved the length bound for
$\min\{k,q+2-k\}\le\lfloor((p-2)q+6p-10)/(2p-3)\rfloor$.
Chen, Huang and Zhang \cite[Theorem~1.1]{chen-odd} proved it
for $p\ge5$. Chen, Huang, Wu and Zhang
\cite[Theorem~1.1]{CHWZ} resolved the linear MDS conjecture
in all characteristics.

The classification gives a short proof of the length bound
for odd $q$.

\begin{cor}
For odd $q$ and $2\le k\le q$, the maximum length of a linear
MDS code of dimension $k$ over $\F_q$ is $q+1$.
\end{cor}
\begin{proof}
The columns in \eqref{eq:standard} give length $q+1$. From any
longer arc we can retain $q+2$ points. Duality at this length
lets us assume $2\le k\le(q+1)/2$. A line has only $q+1$ points.
In the plane every line through an arc point would contain a
second arc point, since the other $q+1$ points give distinct
lines. The lines through an external point would then partition
the $q+2$ points into pairs, impossible for odd $q$.

For $k\ge4$ project from any point. The remaining $q+1$ points
form an arc of rank $k-1$, classical by the theorem. Indeed,
for $q=9$ we have $k-1\le4$. Two such projections suffice by
Lemma~\ref{lem:line} and its third consequence. This would put
$q+2$ points on a normal rational curve over $\F_q$.
\end{proof}

\medskip
\noindent\textbf{AI declaration.}
ChatGPT was used in the preparation of this manuscript, including
exploration of proof strategies, proof checking and revision of the exposition.


\begin{thebibliography}{99}
\setlength{\itemsep}{3pt plus 1pt minus 1pt}

\bibitem{ball}
S. Ball, On sets of vectors of a finite vector space in which every
subset of basis size is a basis,
\emph{J. Eur. Math. Soc.} \textbf{14} (2012), 733--748.

\bibitem{ball-quadrics}
S. Ball, On arcs and quadrics, in \emph{Arithmetic of Finite Fields},
WAIFI 2016, Lecture Notes in Computer Science, vol.~10064,
Springer, 2017,
pp.~95--102.

\bibitem{ball-debeule}
S. Ball and J. De Beule, On sets of vectors of a finite vector space
in which every subset of basis size is a basis II,
\emph{Des. Codes Cryptogr.} \textbf{65} (2012), 5--14.

\bibitem{planar-arcs}
S. Ball and M. Lavrauw, Planar arcs,
\emph{J. Combin. Theory Ser. A} \textbf{160} (2018), 261--287.

\bibitem{ball-lavrauw}
S. Ball and M. Lavrauw, Arcs in finite projective spaces,
\emph{EMS Surv. Math. Sci.} \textbf{6} (2019), 133--172.
Numbering as in \href{https://arxiv.org/abs/1908.10772v2}{arXiv:1908.10772v2}.

\bibitem{ball-pepe}
S. Ball and V. Pepe, On varieties defined by large sets of quadrics
and their application to error-correcting codes,
\emph{Discrete Math.} \textbf{343} (2020), Article 112007.

\bibitem{beelen-et-al}
P. Beelen, D. Glynn, T. H\o holdt and K. Kaipa,
Counting generalized Reed--Solomon codes,
\emph{Adv. Math. Commun.} \textbf{11} (2017), 777--790.

\bibitem{bier}
T. Bier, Eine homologische Interpretation gewisser Inzidenzmatrizen
mod $p$, \emph{Math. Ann.} \textbf{297} (1993), 289--302.

\bibitem{bose}
R. C. Bose, Mathematical theory of the symmetrical factorial design,
\emph{Sankhy\=a} \textbf{8} (1947), 107--166.

\bibitem{bruen-thas-blokhuis}
A. A. Bruen, J. A. Thas and A. Blokhuis,
On M.D.S. codes, arcs in $\mathrm{PG}(n,q)$ with $q$ even,
and a solution of three fundamental problems of B. Segre,
\emph{Invent. Math.} \textbf{92} (1988), 441--459.

\bibitem{chandler}
D. B. Chandler, P. Sin and Q. Xiang,
The Smith group of the hypercube graph,
\emph{Des. Codes Cryptogr.} \textbf{84} (2017), 283--294.

\bibitem{chao-kaneta}
J. M. Chao and H. Kaneta, Classical arcs in $\mathrm{PG}(r,q)$ for
$23\le q\le29$, \emph{Discrete Math.} \textbf{226} (2001), 377--385.

\bibitem{CHWZ}
B. Chen, J. Huang, H. Wu and G. Zhang,
The linear MDS conjecture, preprint,
\href{https://arxiv.org/abs/2612.43509v2}{arXiv:2612.43509v2} (2026).

\bibitem{chen-odd}
B. Chen, J. Huang and G. Zhang,
MDS conjecture in characteristic at least five,
preprint, \href{https://arxiv.org/abs/2612.20692v1}{arXiv:2612.20692v1} (2026).

\bibitem{chowdhury}
A. Chowdhury, Inclusion matrices and the MDS conjecture,
\emph{Electron. J. Combin.} \textbf{23} (2016), Paper 4.29.

\bibitem{fan}
X. Fan, A linear-in-$q$ range of dimensions for the MDS conjecture
over $\mathbb F_q$ in odd characteristic,
preprint, \href{https://arxiv.org/abs/2610.03740v2}{arXiv:2610.03740v2} (2026).

\bibitem{glynn}
D. G. Glynn, The non-classical 10-arc of $\mathrm{PG}(4,9)$,
\emph{Discrete Math.} \textbf{59} (1986), 43--51.

\bibitem{glynn-quadrics}
D. G. Glynn, On the construction of arcs using quadrics,
\emph{Australas. J. Combin.} \textbf{9} (1994), 3--19.

\bibitem{greene-kleitman}
C. Greene and D. J. Kleitman, Proof techniques in the theory of finite
sets, in G.-C. Rota (ed.), \emph{Studies in Combinatorics},
MAA Studies in Mathematics, vol.~17, Mathematical Association of America,
1978, pp.~22--79.

\bibitem{hirschfeld-storme}
J. W. P. Hirschfeld and L. Storme,
The packing problem in statistics, coding theory and finite projective
spaces: update 2001, in \emph{Finite Geometries}, Dev. Math., vol.~3,
Kluwer, 2001, pp.~201--246.

\bibitem{hirschfeld-thas}
J. W. P. Hirschfeld and J. A. Thas, Open problems in finite
projective spaces, \emph{Finite Fields Appl.} \textbf{32} (2015), 44--81.

\bibitem{kaneta-maruta}
H. Kaneta and T. Maruta, An elementary proof and an extension of
Thas' theorem on $k$-arcs, \emph{Math. Proc. Cambridge Philos. Soc.}
\textbf{105} (1989), 459--462.

\bibitem{mnukhin-siemons}
V. Mnukhin and J. Siemons, The modular homology of inclusion maps
and group actions, \emph{J. Combin. Theory Ser. A} \textbf{74}
(1996), 287--300.

\bibitem{reed-solomon}
I. S. Reed and G. Solomon, Polynomial codes over certain finite
fields, \emph{J. Soc. Indust. Appl. Math.} \textbf{8} (1960), 300--304.

\bibitem{roth-lempel}
R. M. Roth and A. Lempel, On MDS codes via Cauchy matrices,
\emph{IEEE Trans. Inform. Theory} \textbf{35} (1989), 1314--1319.

\bibitem{roth-seroussi}
R. M. Roth and G. Seroussi, On generator matrices of MDS codes,
\emph{IEEE Trans. Inform. Theory} \textbf{31} (1985), 826--830.

\bibitem{segre-curves}
B. Segre, Curve razionali normali e $k$-archi negli spazi finiti,
\emph{Ann. Mat. Pura Appl.} \textbf{39} (1955), 357--379.

\bibitem{segre-ovals}
B. Segre, Ovals in a finite projective plane,
\emph{Canad. J. Math.} \textbf{7} (1955), 414--416.

\bibitem{storme-thas}
L. Storme and J. A. Thas, M.D.S. codes and arcs in $\mathrm{PG}(n,q)$
with $q$ even: an improvement of the bounds of Bruen, Thas, and Blokhuis,
\emph{J. Combin. Theory Ser. A} \textbf{62} (1993), 139--154.

\bibitem{thas-curves}
J. A. Thas, Normal rational curves and $k$-arcs in Galois spaces,
\emph{Rend. Mat.} (6) \textbf{1} (1968), 331--334.
\end{thebibliography}
\end{document}